\documentclass[11pt,a4paper]{article}
\usepackage[hcentering,top=2cm,width=17cm,height=24.9cm,footskip=26pt]{geometry}
\usepackage{amsmath,amssymb,amsthm}
\usepackage{microtype,needspace}
\usepackage{tikz}
\usepackage[font=small,labelfont=bf,labelsep=period]{caption}
\usepackage[colorlinks,allcolors=blue]{hyperref}
\makeatletter
\renewcommand\section{\@startsection{section}{1}{\z@}%
  {-3.2ex \@plus -1ex \@minus -.2ex}%
  {1.9ex \@plus .2ex}{\normalfont\large\bfseries}}
\renewcommand\subsection{\@startsection{subsection}{2}{\z@}%
  {-2.6ex \@plus -.6ex \@minus -.2ex}%
  {1.35ex \@plus .2ex}{\normalfont\normalsize\itshape}}
\renewcommand{\@seccntformat}[1]{\csname the#1\endcsname.\enspace}
\makeatother
\AtBeginDocument{%
  \setlength{\topsep}{5pt plus 1pt minus 1pt}%
  \setlength{\abovedisplayskip}{7pt plus 2pt minus 2pt}%
  \setlength{\belowdisplayskip}{7pt plus 2pt minus 2pt}%
  \setlength{\abovedisplayshortskip}{2pt plus 1pt}%
  \setlength{\belowdisplayshortskip}{5pt plus 2pt minus 2pt}}

\newtheorem{theorem}{Theorem}[section]
\newtheorem{lemma}{Lemma}[section]
\newtheorem{corollary}[theorem]{Corollary}

\newcounter{proofgroup}
\newtheoremstyle{localclaim}{}{}{\itshape}{}{\bfseries}{}{.5em}%
  {\thmname{#1}\thmnumber{ #2}\thmnote{ (#3)}.}
\theoremstyle{localclaim}
\newtheorem{claim}{Claim}[proofgroup]

\theoremstyle{definition}
\newtheorem{example}[theorem]{Example}
\newtheorem{remark}[theorem]{Remark}
\newtheorem{problem}[theorem]{Problem}
\newtheorem{prop}{Proposition}[section]

\newtheorem{case}{Case}[proofgroup]

\newtheorem{subcase}{Subcase}[case]
\newif\ifinsideproof
\AddToHook{env/proof/begin}{%
  \ifinsideproof\else
    \insideprooftrue
    \stepcounter{proofgroup}%
  \fi}

\newcommand{\ep}{\varepsilon}
\newcommand{\HH}{H_{\pi}}
\newcommand{\ord}{\mathcal{O}}
\newcommand{\ssec}[1]{\smallskip\noindent\emph{#1.}\enspace}
\counterwithin{figure}{section}
\newcommand{\N}{N}
\newcommand{\dt}{d}
\newcommand{\card}[1]{\lvert#1\rvert}
\newcommand{\set}[1]{\{#1\}}
\newcommand{\oddT}{\mathcal{T}}
\newcommand{\ed}{\mathrm{e}}
\newcommand{\sm}{\setminus}
\newcommand{\ds}{T_{xy}}

\definecolor{AttachRed}{RGB}{205,24,31}
\tikzset{
  illustration/.style={
    scale=.68,transform shape,font=\large,
    inner sep=1.4pt,outer sep=0pt,
    line cap=round,line join=round},
  region/.style={draw=black,line width=.9pt},
  treeedge/.style={region},
  formeredge/.style={draw=black!63,line width=.78pt,
    dash pattern=on 3.6pt off 2.65pt},
  fresh/.style={draw=AttachRed,line width=1.28pt},
  highlight/.style={fresh},
  point/.style={circle,draw=black,fill=black,minimum size=5.8pt,
    inner sep=0pt,outer sep=0pt}
}
\newcommand{\pointat}[1]{\node[point] at (#1) {};}
\newcommand{\namedpoint}[3]{%
  \pointat{#1}
  \node[#2=5.25pt,inner sep=.5pt] at (#1) {\(#3\)};}
\newcommand{\vcontinuation}[2]{%
  \foreach \dy in {-.185,0,.185}
    \fill (#1,{#2+\dy}) circle[radius=1.02pt];}
\newcommand{\hcontinuation}[2]{%
  \foreach \dx in {-.23,0,.23}
    \fill ({#1+\dx},#2) circle[radius=1.02pt];}
\newcommand{\sides}[2]{%
  \coordinate (x) at (-1.52,0);
  \coordinate (y) at ( 1.52,0);
  \draw[region] (-5,0) ellipse [x radius=.94,y radius=2.40];
  \draw[region] ( 5,0) ellipse [x radius=.94,y radius=2.40];
  \node[left=5pt]  at (-5.94,0) {\(#1\)};
  \node[right=5pt] at ( 5.94,0) {\(#2\)};
  \draw[treeedge] (x)--(y);}
\newcommand{\showcenters}{%
  \namedpoint{x}{below}{x}
  \namedpoint{y}{below}{y}}

\begin{document}
\title{\bfseries Extremal and structural results on odd spanning trees\footnote{Partially supported by the NSF of Fujian
(No.\ 2026J001968) and NSFC (No.\ 12601669).}}

\author{Hongzhang Chen$^{a}$, \, Gang Zhang$^{b}$, \, Jianxi Li$^{b,}$\thanks{Corresponding
author. Email addresses: \href{mailto:mnhzchern@gmail.com}{mnhzchern@gmail.com},
\href{mailto:gzh_ang@163.com}{gzh\_ang@163.com},
\href{mailto:ptjxli@hotmail.com}{ptjxli@hotmail.com}.}\\
$^{a}$School of Mathematics and Statistics,\\
Lanzhou University, Lanzhou, Gansu, P.R. China\\
$^{b}$School of Mathematics and Statistics \&\\
Fujian Key Laboratory of Granular Computing and Applications,\\
Minnan Normal University, Zhangzhou, Fujian, P.R. China}

\date{}
\maketitle

\begin{abstract}
An odd spanning tree (OST) is a spanning tree in which every
vertex has odd degree. Zheng and Wu (2025) proved that every
graph \(G\) of even order \(n\) with \(\delta(G)\ge\frac{n}{2}+1\)
contains an OST. In this paper, we sharpen their result by showing that, for
even \(n\ge10\), the weaker condition
\(\delta(G)\ge\frac{n}{2}-1\)  guarantees an OST apart from
a few explicitly described families of exceptions. For graphs
of even order with \(\delta(G)\ge\frac{n}{2}\), we determine
which edges belong to an OST. For arbitrary connected graphs, we
establish a necessary and sufficient condition for a prescribed
edge to belong to an OST in terms of perfect matchings in
auxiliary graphs. We further prove that every edge of a
biconnected chordal graph of even order belongs to an OST.
For connected subcubic graphs of even order \(n\ge4\), we show
that the number of OSTs containing a prescribed edge set \(F\)
equals the number of connected dominating sets of cardinality
\(\frac{n}{2}-1\) that cover every edge of \(F\).
Finally, we extend Zheng and Wu's characterization of connected
split graphs admitting no OST to graphs of even order with a
dominating clique \(D\). We also determine exactly when
\(\card D\) and \(G-D\) guarantee an OST for every choice of
edges between \(D\) and \(G-D\) that preserves domination.


\end{abstract}

\section{Introduction}\label{sec-1}

All graphs in this paper are finite, simple and undirected.
For a graph \(G\), we denote its vertex set and edge set by
\(V(G)\) and \(E(G)\), respectively, and write
\(n=\card{V(G)}\) for its order. The maximum and minimum
degrees of \(G\) are \(\Delta(G)\) and \(\delta(G)\),
and \(\overline{G}\) denotes its complement. 
A tree \(T\) is \emph{odd} if \(\dt_T(v)\) is odd for every
\(v\in V(T)\). An \emph{odd spanning tree} (OST) of \(G\) is an odd
tree \(T\) such that \(V(T)=V(G)\) and \(E(T)\subseteq E(G)\).
Since the sum of the degrees of an odd tree \(T\) is
\(2\card{E(T)}\), the number of vertices of \(T\) must be even.

Scott~\cite{Scott} proved that every connected graph of even
order has a spanning forest whose components are induced odd
trees. Gutin~\cite{Gutin} gave a short proof. The two end edges
of the path \(P_4\) form such a forest, yet the only spanning
tree of \(P_4\) has two vertices of degree two. 
For a positive even integer \(n\), the complete graph \(K_n\)
contains an odd spanning star centered at any prescribed vertex.
Feng, Chen and Wu~\cite{FCW} used Pr\"ufer codes to count the
OSTs of \(K_n\). Chen and Feng~\cite{Chen2027} obtained a
counting formula for OSTs in almost multipartite graphs. 

How large must the minimum degree of a graph of even order be
to guarantee an OST? Every OST is a homeomorphically irreducible
spanning tree (HIST), that is, a spanning tree with no vertex
of degree two. Albertson et al.~\cite{ABHT} proved that, for
some constant \(c>0\), every connected graph \(G\) of order
\(n\) with \(\delta(G)\ge c\sqrt{n}\) contains a HIST.
Even a connected graph with \(\delta(G)=\frac{n}{2}\), however,
may have no OST. Zheng and Wu~\cite{ZW}
proved that every graph \(G\) of even order \(n\) with 
minimum degree \(\delta(G)\ge\frac{n}{2}+1\) contains an OST.
They also observed that a complete bipartite graph with both
parts of even cardinality has no OST.
In particular, the complete bipartite graph
\(K_{\frac{n}{2},\frac{n}{2}}\) shows that the minimum degree
bound of Zheng and Wu is best possible when \(n\equiv0\pmod4\).
For \(n\equiv2\pmod4\), however, the same graph admits an OST.
This distinction suggests that the minimum degree
condition may depend on the residue class of \(n\) modulo four.
It is therefore of interest to determine how far the minimum
degree bound can be lowered and to characterize the exceptional
graphs that arise at smaller values of the minimum degree.

A related problem concerns OSTs containing a
prescribed edge. For \(n\equiv2\pmod4\), every edge of
\(K_{\frac{n}{2},\frac{n}{2}}\) belongs to an OST.
However, when \(n\ge6\), adding an edge within either part
produces a graph in which the newly added edge belongs to no
OST. Thus the existence of an OST
does not ensure that every edge lies in one. This motivates the
study of structural conditions under which every edge of a graph
belongs to an OST.

Our main results are as follows.
\begin{itemize}
\setlength{\itemsep}{3pt}
\setlength{\parsep}{0pt}

\item For even \(n\ge10\), we classify all graphs \(G\) of order
\(n\) with \(\delta(G)\ge\frac{n}{2}-1\) that admit no OST
(Theorem~\ref{thm-2.2}). For \(n=8\), there is exactly one
additional exception up to isomorphism (Remark~\ref{rem-2.3}). 
For even \(n\) and \(\delta(G)\ge\frac{n}{2}\), we determine
precisely which edges of \(G\) belong to no OST
(Theorem~\ref{thm-2.4}). In particular, the sharp minimum degree
bound for every edge to lie in an OST is \(\frac{n}{2}+1\)
for every even \(n\ge4\).

\item We establish a matching formula for the minimum number of
vertices of even degree in a spanning tree containing a prescribed
edge \(xy\) (Theorem~\ref{thm-2.6}). In particular, \(xy\) belongs
to an OST if and only if the auxiliary graph \(\HH\) has a perfect
matching for some connected ordering \(\pi\) beginning with
\(x,y\) (Corollary~\ref{cor-2.7}). We also prove that every edge
of a biconnected chordal graph of even order belongs to an OST
(Theorem~\ref{thm-2.11}).

\item For connected subcubic graphs \(G\) of even order \(n\ge4\),
we count the OSTs containing a prescribed set of edges in terms
of minimum connected dominating sets (Theorem~\ref{thm-2.12}).
Moreover, every edge of \(G\) belongs to an OST if and only if
\(\gamma_c(G)=\frac{n}{2}-1\) and the union of all minimum
connected dominating sets of \(G\) is a vertex cover of \(G\)
(Corollary~\ref{cor-2.13}).

\item We extend Zheng and Wu's characterization of connected
split graphs admitting no OST to graphs of even order with a
dominating clique \(D\) (Theorem~\ref{thm-2.16}). We also give
a necessary and sufficient condition for \(\card D\) and \(G-D\)
alone to guarantee the existence of an OST
(Theorem~\ref{thm-2.19}).

\end{itemize}

Section~\ref{sec-2} introduces the notation and states the main
results. Section~\ref{sec-3} proves the minimum degree classification,
including the case \(n=8\). Sections~\ref{sec-4} and~\ref{sec-5}
contain the proofs for prescribed edges and dominating cliques,
respectively.

\section{Preliminaries and main results}\label{sec-2}

For a vertex \(v\in V(G)\), let \(\N(v)\) denote the set of
neighbors of \(v\) in \(G\). We write \(\N[v]=\N(v)\cup\set v\)
and \(\dt_G(v)=\card{\N(v)}\) for the closed neighborhood and
the degree of \(v\), respectively. For \(S\subseteq V(G)\), let
\(\N_S(v)=\N(v)\cap S\) and \(\dt_S(v)=\card{\N_S(v)}\).
We denote by \(G[S]\) the subgraph of \(G\) induced by \(S\)
and write \(G-S=G[V(G)\sm S]\). For \(F\subseteq E(G)\),
let \(G-F\) denote the spanning subgraph of \(G\) with edge
set \(E(G)\sm F\). Let \(c(G)\) and \(o(G)\) denote the number
of components of \(G\) and the number of components of odd order
in \(G\), respectively. Both counts are zero for the graph
with no vertices. For disjoint sets \(S,R\subseteq V(G)\), let
\(\ed(S,R)\) denote the number of edges of \(G\) joining \(S\)
to \(R\).

Two necessary conditions for the existence of an OST, due to Zheng and
Wu~\cite[Propositions~2.4 and~2.5]{ZW},
follow from a simple parity argument. For a spanning tree \(T\)
of \(G\) and \(S\subseteq V(G)\), let
\(\ed_T(S,V(G)\sm S)\) denote the number of edges of \(T\)
joining \(S\) and \(V(G)\sm S\). If \(T\) is odd, then
\begin{equation}\label{e-1}
   \ed_T(S,V(G)\sm S)
   =\sum_{v\in S}\dt_T(v)-2\card{E(T[S])}
   \equiv\card S\pmod2.
\end{equation}
In particular, if \(G\) is bipartite and \(S\) is either part
of its bipartition, then
\(\ed_T(S,V(G)\sm S)=n-1\equiv1\pmod2\).
Thus both parts have odd cardinality by~\eqref{e-1}.
Similarly, if \(S\) is the vertex set of either component
obtained by deleting a bridge of \(G\), then
\(\ed_T(S,V(G)\sm S)=1\). Hence both components have odd
order by~\eqref{e-1}.

\subsection{Minimum degree}\label{subsec-2.1}

Zheng and Wu \cite{ZW} established the following minimum degree condition
for the existence of an OST.

\begin{theorem}[{\cite{ZW}}]\label{thm-2.1}
Let \(G\) be a graph of even order \(n\). If
\[
   \delta(G)\ge\frac{n}{2}+1,
\]
then \(G\) contains an OST.
\end{theorem}

Theorem~\ref{thm-2.1} has been extended in two directions.
Liu and Wu, as reported in~\cite[Section~5]{ZW}, obtained
the same conclusion under the weaker condition that
\(\dt_G(u)+\dt_G(v)\ge n+1\) for every pair of nonadjacent
vertices \(u,v\in V(G)\). More recently, Yan and Wang~\cite{YW}
extended Theorem~\ref{thm-2.1} to spanning trees with prescribed
degree congruences.

For even \(n \geq 2\), let \(2K_{\frac{n}{2}}\) denote the disjoint
union of two copies of \(K_{\frac{n}{2}}\), and let
\(B_{\frac{n}{2}}\) be the graph obtained from
\(2K_{\frac{n}{2}}\) by adding an edge between its two
components. Let \(\mathcal M\) denote the family of all matchings
in \(K_{\frac{n}{2},\frac{n}{2}}\), including the empty matching.
Our first main result is the following refinement of
Theorem~\ref{thm-2.1}.

\begin{theorem}\label{thm-2.2}
Let \(G\) be a graph of even order \(n\ge10\) with
\(\delta(G)\ge\frac{n}{2}-1\). Then \(G\) has an OST unless
it is isomorphic to a member of the family
\[
 \mathcal F_n=
 \begin{cases}
  \{2K_{\frac{n}{2}},\,B_{\frac{n}{2}}\}\cup
     \{K_{\frac{n}{2},\frac{n}{2}}-M\mid M\in\mathcal M\},
       & n\equiv0\pmod4,\\[8pt]
  \{2K_{\frac{n}{2}},\,K_{\frac{n}{2}-1,\frac{n}{2}+1}\},
       & n\equiv2\pmod4.
 \end{cases}
\]
None of the graphs in \(\mathcal F_n\) admits an OST.
\end{theorem}

\begin{remark}\label{rem-2.3}
For \(n=8\) and \(\delta(G)\ge3\), Theorem~\ref{thm-2.2} holds
with exactly one additional exception, the graph \(G'\) in
Figure~\ref{fig-2.1}. To construct \(G'\), take two disjoint copies
of \(K_4\), delete an edge \(a_ib_i\) from copy \(i\) for
\(i=1,2\), and add \(a_1a_2\) and \(b_1b_2\). 
The graph \(G'\) is cubic. Since it is connected and contains
a triangle, it is isomorphic neither to \(2K_4\) nor to any
graph of the form \(K_{4,4}-M\).
Each edge within a copy lies on a triangle, and the two added
edges lie on a common cycle. Thus \(G'\) has no bridge and
cannot be isomorphic to \(B_4\). Hence the bound
\(n\ge10\) is sharp for the list \(\mathcal F_n\).
\end{remark}

We next determine which edges can be prescribed under the
condition \(\delta(G)\ge\frac{n}{2}\).

\begin{theorem}\label{thm-2.4}
Let \(G\) be a graph of even order \(n\ge2\) with
\(\delta(G)\ge\frac{n}{2}\), and let \(xy\in E(G)\).
Then \(G\) has an OST containing \(xy\) unless one of the
following holds.
\begin{enumerate}
\item[\normalfont (i)] \(4\mid n\) and \(G\cong K_{\frac{n}{2},\frac{n}{2}}\).
\item[\normalfont (ii)] \(n\equiv2\pmod4\) and
\(G-\set{xy}\cong K_{\frac{n}{2},\frac{n}{2}}\).
\end{enumerate}
In either case, no OST of \(G\) contains \(xy\).
\end{theorem}

\begin{remark}\label{rem-2.5}
In case~(ii), let \(A,B\) be the two parts of \(G-\set{xy}\),
where \(x,y\in A\). For any \(a\in A\) and \(b\in B\), let
\(T_{ab}\) be the spanning double star with
\[
   E(T_{ab})=\set{av:v\in B}\cup\set{ub:u\in A}.
\]
Since \(\dt_{T_{ab}}(a)=\dt_{T_{ab}}(b)=\frac{n}{2}
\equiv1\pmod2\) and all other vertices are leaves, \(T_{ab}\)
is an OST. Hence
\[
   \bigcup_{T\text{ an OST of }G}E(T)=E(G)\sm\set{xy}.
\]
Both exceptional graphs have minimum degree \(\frac{n}{2}\).
Case~(i) occurs for every \(n\ge4\) divisible by four, and
case~(ii) occurs for every \(n\ge6\) with \(n\equiv2\pmod4\).
Thus, for every even \(n\ge4\), Theorem~\ref{thm-2.4} implies
that \(\frac{n}{2}+1\) is the sharp minimum degree bound for
prescribing an edge.
\end{remark}

\subsection{Prescribed edges and matchings}\label{subsec-2.2}

We now consider prescribed edges without a minimum degree assumption.
For a connected graph \(G\) of order \(n\ge2\), an ordering \(\pi=(v_1,\ldots,v_n)\) of \(V(G)\) is said to be
\emph{connected} if each \(v_i\) with \(i\ge2\) has a neighbor
in \(\set{v_1,\ldots,v_{i-1}}\). For \(xy\in E(G)\), let
\(\ord_{xy}\) denote the
set of all connected orderings of \(V(G)\) with \(v_1=x\) and
\(v_2=y\). For \(\pi\in\ord_{xy}\), let
\(A_i=\N(v_i)\cap\set{v_1,\ldots,v_{i-1}}\) for \(3\le i\le n\).
Define the auxiliary graph \(\HH\) with vertex set
\(V(G)\sm\set{x,y}\), in which two distinct vertices \(v_i\)
and \(v_j\) are adjacent if and only if
\(A_i\cap A_j\ne\varnothing\).

For \(xy\in E(G)\), let \(\ep(G,xy)\) be the minimum number of
vertices of even degree among all spanning trees of \(G\)
containing \(xy\). Thus \(xy\) belongs to an OST of \(G\) if and
only if \(\ep(G,xy)=0\). We use the matching formula of Tutte
and Berge~\cite{Berge,Tutte} to express \(\ep(G,xy)\) in terms
of the graphs \(\HH\).

\begin{theorem}\label{thm-2.6}
Let \(G\) be a connected graph of order \(n\ge2\). Then for every
\(xy\in E(G)\), we have
\[
   \ep(G,xy)=\min_{\pi\in\ord_{xy}}\,
   \max_{S\subseteq V(\HH)}
   \bigl(o(\HH-S)-\card S\bigr).
\]
\end{theorem}

For a fixed ordering \(\pi\), the inner maximum is zero
precisely when \(\HH\) has a perfect matching.

\begin{corollary}\label{cor-2.7}
Let \(G\) be a connected graph of order \(n\ge2\) and let
\(xy\in E(G)\). Then \(xy\) belongs to an OST
of \(G\) if and only if \(\HH\) has a perfect matching for
some \(\pi\in\ord_{xy}\).
\end{corollary}

\begin{corollary}\label{cor-2.8}
Let \(G\) be a connected graph of order \(n\ge2\).
Then \(G\) has an OST if and only if there
exists a connected ordering \(\pi\) of \(V(G)\) such that
$o(\HH-S)\le\card S$
for every  $S\subseteq V(\HH)$.
\end{corollary}

\begin{remark}\label{rem-2.9}
For a fixed ordering \(\pi\), the inner maximum in
Theorem~\ref{thm-2.6} can be computed in polynomial time by
finding a maximum matching in \(\HH\). If we could also find
an optimal ordering in polynomial time, we could test each
edge in turn to decide whether \(G\) has an OST.
Douglas~\cite{Douglas} proved that this decision problem is
\(\mathrm{NP}\)-complete even for planar graphs of
maximum degree three.
\end{remark}

Theorem~\ref{thm-2.6} concerns a single prescribed edge.
The following recursion finds all edges that lie in an OST.
Let \(G\) be a connected graph of even order \(n\ge2\).
Identify each edge \(xy\) with the unordered pair \(\set{x,y}\).
Let \(\mathcal S_n=\set{V(G)}\). For the even integers \(k\)
with \(4\le k\le n\), taken in decreasing order, define
\[
   \mathcal S_{k-2}
   =\left\{
      S\sm\set{u,v}\,\middle|\,
      S\in\mathcal S_k,\ u,v\in S,\ u\ne v,\
      \N_S(u)\cap\N_S(v)\ne\varnothing
   \right\}.
\]

\begin{corollary}\label{cor-2.10}
Let \(G\) be a connected graph of even order \(n\ge2\). 
For every \(xy\in E(G)\), we have \(\ep(G,xy)=0\) if and
only if \(\set{x,y}\in\mathcal S_2\).
In particular, every edge of \(G\) belongs to some OST if and
only if \(E(G)\subseteq\mathcal S_2\).
\end{corollary}

Here the OST may depend on the prescribed edge. Since
\(\mathcal S_{2k}\subseteq\binom{V(G)}{2k}\), the number of
distinct sets generated by the recursion satisfies
\[
   \sum_{k=1}^{\frac{n}{2}}\card{\mathcal S_{2k}}
   \le\sum_{k=1}^{\frac{n}{2}}\binom{n}{2k}
   =2^{n-1}-1.
\]

A graph is \emph{chordal} if every cycle of length at least four
has a chord. It is \emph{biconnected} if it has at least three
vertices and remains connected after the deletion of any one vertex.

\begin{theorem}\label{thm-2.11}
Every edge of a biconnected chordal graph of even order belongs
to an OST.
\end{theorem}

\subsection{Subcubic graphs}\label{subsec-2.3}

A graph \(G\) is \emph{subcubic} if \(\Delta(G)\le3\) and
\emph{cubic} if \(\dt_G(v)=3\) for every \(v\in V(G)\).
If \(T\) is an OST of a subcubic graph \(G\), then every
internal vertex \(v\) of \(T\) satisfies
\(\dt_T(v)=\dt_G(v)=3\). Thus \(T\) contains every edge of
\(G\) incident with an internal vertex of \(T\).

A set \(D\subseteq V(G)\) is a \emph{connected dominating set}
of \(G\) if \(G[D]\) is connected and \(\dt_D(v)\ge1\) for
every \(v\in V(G)\sm D\). The \emph{connected domination number}
\(\gamma_c(G)\) is the minimum cardinality of a connected
dominating set of \(G\). We say that \(D\) \emph{covers} an
edge \(xy\in E(G)\) if \(D\cap\set{x,y}\ne\varnothing\).

\begin{theorem}\label{thm-2.12}
Let \(G\) be a connected subcubic graph of even order \(n\ge4\)
and let \(F\subseteq E(G)\). Denote by \(\mathcal D_F\) the family
of connected dominating sets \(D\) of \(G\) such that
\(\card D=\gamma_c(G)\) and \(D\) covers every edge of \(F\).
Then \(\gamma_c(G)\ge\frac{n}{2}-1\) and
\[
   \card{\set{T\mid T\text{ is an OST of }G,\ F\subseteq E(T)}}
   =
   \begin{cases}
      \card{\mathcal D_F}, & \gamma_c(G)=\frac{n}{2}-1,\\[4pt]
      0, & \gamma_c(G)>\frac{n}{2}-1.
   \end{cases}
\]
\end{theorem}

\begin{corollary}\label{cor-2.13}
Let \(G\) be a connected subcubic graph of even order \(n\ge4\).
Every edge of \(G\) belongs to an OST if and only if
\(\gamma_c(G)=\frac{n}{2}-1\) and the union of all minimum
connected dominating sets of \(G\) is a vertex cover of \(G\).
\end{corollary}

The \(3\)-Decomposition Conjecture of Hoffmann-Ostenhof asserts
that every connected cubic graph admits an edge decomposition
into a spanning tree, a collection of pairwise disjoint cycles
and a matching. Ma~\cite{Ma} proved the conjecture in a preprint.
A shorter proof is due to Kostochka, Ma, Wu and Xiang~\cite{KMWX}. 
For any spanning tree \(T\) of a cubic graph \(G\), we have
\(\dt_{G-E(T)}(v)=3-\dt_T(v)\) for every \(v\in V(G)\).
Thus \(T\) is an OST if and only if every nontrivial component
of \(G-E(T)\) is a cycle. Corollary~\ref{cor-2.13}
characterizes the connected cubic graphs \(G\) in which, for
each \(e\in E(G)\), one can choose such a decomposition with
an empty matching and \(e\in E(T)\).

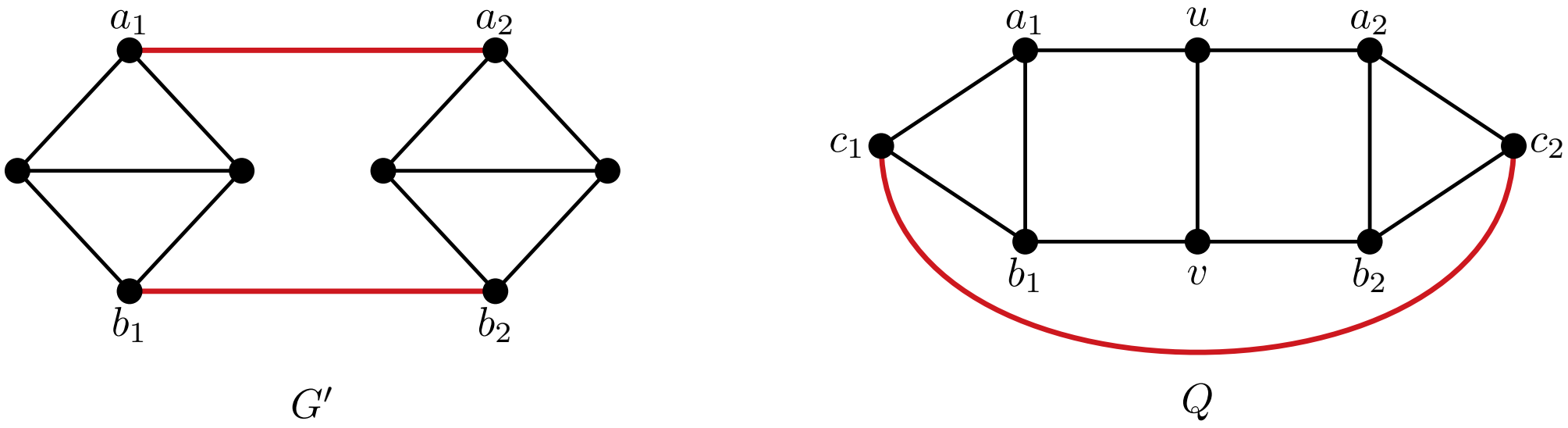
\begin{figure}[!htbp]
\centering
\begin{tikzpicture}[x=1cm,y=1cm,font=\small,inner sep=1.6pt,line cap=round,line join=round]
\begin{scope}[shift={(-3.85,0)}]
  \foreach \i/\s in {1/-1,2/1}{
    \coordinate (a\i) at (1.55*\s,1.02);
    \coordinate (b\i) at (1.55*\s,-1.02);
    \coordinate (g\i) at (2.5*\s,0);
    \coordinate (h\i) at (.6*\s,0);
    \draw[treeedge] (a\i)--(g\i)--(b\i)--(h\i)--cycle (g\i)--(h\i);
  }
  \draw[fresh] (a1)--(a2) (b1)--(b2);
  \foreach \i in {1,2}{
    \foreach \t in {a,b,g,h}{\node[point] at (\t\i) {};}
    \node[above=2pt] at (a\i) {\(a_{\i}\)};
    \node[below=2pt] at (b\i) {\(b_{\i}\)};
  }
  \node at (0,-1.96) {\(G'\)};
\end{scope}
\begin{scope}[shift={(3.65,0)}]
  \coordinate (u) at (0,1.02);
  \coordinate (v) at (0,-.6);
  \draw[treeedge] (u)--(v);
  \foreach \i/\s in {1/-1,2/1}{
    \coordinate (a\i) at (1.46*\s,1.02);
    \coordinate (b\i) at (1.46*\s,-.6);
    \coordinate (c\i) at (2.68*\s,.21);
    \draw[treeedge] (a\i)--(b\i)--(c\i)--cycle (u)--(a\i) (v)--(b\i);
  }
  \draw[fresh] (c1) .. controls (-2.68,-2.12) and (2.68,-2.12) .. (c2);
  \foreach \i in {1,2}{
    \foreach \t in {a,b,c}{\node[point] at (\t\i) {};}
    \node[above=2pt] at (a\i) {\(a_{\i}\)};
    \node[below=2pt] at (b\i) {\(b_{\i}\)};
  }
  \namedpoint{u}{above}{u} \namedpoint{v}{below}{v}
  \node[left=2pt] at (c1) {\(c_1\)};
  \node[right=2pt] at (c2) {\(c_2\)};
  \node at (0,-1.96) {\(Q\)};
\end{scope}
\end{tikzpicture}
\caption{Two cubic graphs of order eight.}
\label{fig-2.1}
\end{figure}

\begin{example}\label{ex-2.14}
A cubic graph admitting an OST may contain an edge that belongs
to no OST. Let \(Q\) be the cubic graph obtained from two
disjoint triangles \(C_i=a_ib_ic_ia_i\), \(i=1,2\), by adding
two vertices \(u,v\) and the edges \(uv\), \(c_1c_2\),
\(ua_i\) and \(vb_i\) for \(i=1,2\). 
Since \(\set{a_1,u,a_2}\) is a connected dominating set of
\(Q\), the lower bound in Theorem~\ref{thm-2.12} yields 
\[
   3=\frac{\card{V(Q)}}{2}-1
   \le\gamma_c(Q)\le\card{\set{a_1,u,a_2}}=3.
\]
Thus \(\gamma_c(Q)=3\), and Theorem~\ref{thm-2.12} with
\(F=\varnothing\) implies that \(Q\) has an OST.

Let \(D\) be any minimum connected dominating set of \(Q\).
Since \(\card D=3\) and \(Q[D]\) is connected, we have
\[
   5\le\sum_{v\in V(Q)\sm D}\dt_D(v)
   =3\card D-2\card{E(Q[D])}
   \le9-2(3-1)=5.
\]
Hence equality holds throughout, so \(\card{E(Q[D])}=2\)
and \(\dt_D(v)=1\) for every \(v\in V(Q)\sm D\).
Consequently, \(\card{D\cap V(C_i)}\le1\) for \(i=1,2\).
Indeed, if \(\card{D\cap V(C_i)}=3\), then
\(\card{E(Q[D])}\ge3\). If \(\card{D\cap V(C_i)}=2\),
then the unique vertex \(v\in V(C_i)\sm D\) satisfies
\(\dt_D(v)\ge2\). Both cases yield a contradiction.  
In \(Q-(E(C_1)\cup E(C_2))\), the edge \(c_1c_2\) forms
a component of order two, whereas \(Q[D]\) is still connected
and has order three. Hence
\(D\cap\set{c_1,c_2}=\varnothing\).
By Theorem~\ref{thm-2.12} with \(F=\set{c_1c_2}\), no OST
of \(Q\) contains \(c_1c_2\). 
Figure~\ref{fig-2.1} highlights the edges \(a_1a_2\) and
\(b_1b_2\) of \(G'\) and the edge \(c_1c_2\) of \(Q\) in red.
\end{example}

\subsection{Dominating cliques}\label{subsec-2.4}

A \emph{split graph} admits a partition into a clique and an
independent set. It is chordal, since any cycle of length at least
four contains two nonconsecutive vertices in the clique. Thus
Theorem~\ref{thm-2.11} applies to every biconnected split graph of
even order.

A subset \(D\subseteq V(G)\) is a \emph{dominating clique} of \(G\)
if \(G[D]\) is complete and every vertex in \(V(G)\sm D\) has
a neighbor in \(D\). Throughout this subsection, let \(G\) be a
graph of even order with a dominating clique \(D\) of size \(k\).
Write \(X=V(G)\sm D\) and \(H=G-D\). Since \(G\) contains an odd
spanning star when \(k=1\), we assume that \(k\ge2\).

Zheng and Wu \cite[Theorem~3.1]{ZW} established the following characterization of
connected split graphs containing an OST.

\begin{theorem}[{\cite{ZW}}]\label{thm-2.15}
Let \(G\) be a connected split graph of even order with a
partition \(V(G)=D\cup X\), where \(D\) is a clique of size
at least two and \(X\) is an independent set. Then \(G\) has
no OST if and only if the following conditions hold.
\begin{enumerate}
\setlength{\itemsep}{2pt}
\setlength{\parskip}{0pt}
\item[\normalfont (i)]
\(\dt_X(a)\equiv1\pmod2\) for every \(a\in D\).

\item[\normalfont (ii)]
\(\N_X(a)\cap\N_X(b)=\varnothing\) for any two distinct
vertices \(a,b\in D\).
\end{enumerate}
\end{theorem}

We extend Theorem~\ref{thm-2.15} to graphs with a dominating
clique by allowing arbitrary edges in \(G[X]\).

\begin{theorem}\label{thm-2.16}
Let \(G\) be a graph of even order with a dominating clique
\(D\) of size at least two. Then \(G\) has no OST
if and only if the following conditions hold.
\begin{enumerate}
\setlength{\itemsep}{2pt}
\setlength{\parskip}{0pt}
\item[\normalfont (i)]
Each vertex \(u\in X\) has a unique neighbor \(f(u)\) in \(D\).

\item[\normalfont (ii)]
For every \(a\in D\), the set
\(X_a=\{u\in X:f(u)=a\}\) has odd cardinality.

\item[\normalfont (iii)]
If two distinct vertices \(u,w\in X\) have a common neighbor
in \(H\), then \(f(u)=f(w)\).
\end{enumerate}
\end{theorem}

\begin{remark}\label{rem-2.17}
If \(G\) is a split graph with clique \(D\) and independent
set \(X\), then \(H\) has no edges, so condition~(iii) of
Theorem~\ref{thm-2.16} holds trivially. Since \(D\) dominates
\(X\), condition~(i) is equivalent to the pairwise disjointness
of the sets \(\N_X(a)\), \(a\in D\). Moreover, under
condition~(i), we have \(X_a=\N_X(a)\) for every \(a\in D\).
Thus Theorem~\ref{thm-2.16} reduces to Theorem~\ref{thm-2.15}.
\end{remark}

As a consequence of Theorem~\ref{thm-2.16}, we obtain the
following characterization for graphs with disconnected
complements.

\begin{corollary}\label{cor-2.18}
Let \(G\) be a graph of even order with disconnected complement.
Then \(G\) has no OST if and only if \(G\) is
a complete bipartite graph with both parts of even cardinality.
\end{corollary}

We next consider when \(k\) and \(H\) alone guarantee the
existence of an OST.

For an integer \(k\ge2\) and a graph \(H\), let
\(\mathcal G(k,H)\) be the family of all graphs obtained from
the disjoint union of \(K_k\) and \(H\) by adding edges between
them so that every vertex of \(H\) has at least one neighbor
in \(K_k\). Let \(b(H)\) denote the number of bipartite
components of \(H\) whose two partite sets both have odd
cardinality.

\begin{theorem}\label{thm-2.19}
Let \(k\ge2\) be an integer and let \(H\) be a graph such that
\(k+\card{V(H)}\) is even. Then every graph in \(\mathcal G(k,H)\)
contains an OST if and only if
\[
   o(H)+2b(H)<k.
\]
\end{theorem}

By Theorem~\ref{thm-2.19} and the inequality
\(b(H)\le c(H)-o(H)\), we obtain the following corollary,
which is sharp by Example~\ref{ex-2.21}.

\begin{corollary}\label{cor-2.20}
Let \(G\) be a graph of even order with a dominating clique
\(D\) of size \(k\ge2\). If
\[
   2c(G-D)-o(G-D)<k,
\]
then \(G\) contains an OST. In particular, if
\(k\ge3\) and \(G-D\) is connected, then \(G\) contains an OST.
\end{corollary}

\begin{figure}[!htbp]
\centering
\begin{tikzpicture}[v/.style={circle,fill=black,inner sep=2.2pt},
  keep/.style={black,line width=.45pt}, every node/.style={font=\small}]
  \draw[keep] (0,.20) ellipse [x radius=6.37cm,y radius=1.02cm];
  \node[left] at (-6.37,.20) {\(D\)};
  \node[left] at (-6.37,-2.02) {\(H\)};
  \foreach \name/\x/\i in {A/-4.92/1,B/-3.07/2,C/1.16/{2r-1},D/3.11/{2r},E/4.96/{2r+1}}{
     \coordinate (a\name) at (\x,0);
     \coordinate (u\name) at (\x,-2.02);
     \draw[keep] (a\name)--(u\name);
     \node[v,label=above:\(a_{\i}\)] at (a\name) {};
     \node[v,label=below:\(u_{\i}\)] at (u\name) {};
  }
  \draw[keep] (uA)--(uB) (uC)--(uD);
  \foreach \x in {-1.31,-.965,-.62}
    \foreach \y in {0,-2.02}
      \fill (\x,\y) circle [radius=1.04pt];
  \draw[AttachRed,line width=1.16pt,shorten >=2.2pt,shorten <=2.2pt] (aA)--(uB);
\end{tikzpicture}
\caption{The equality example for \(k=2r+1\).}
\label{fig-2.2}
\end{figure}
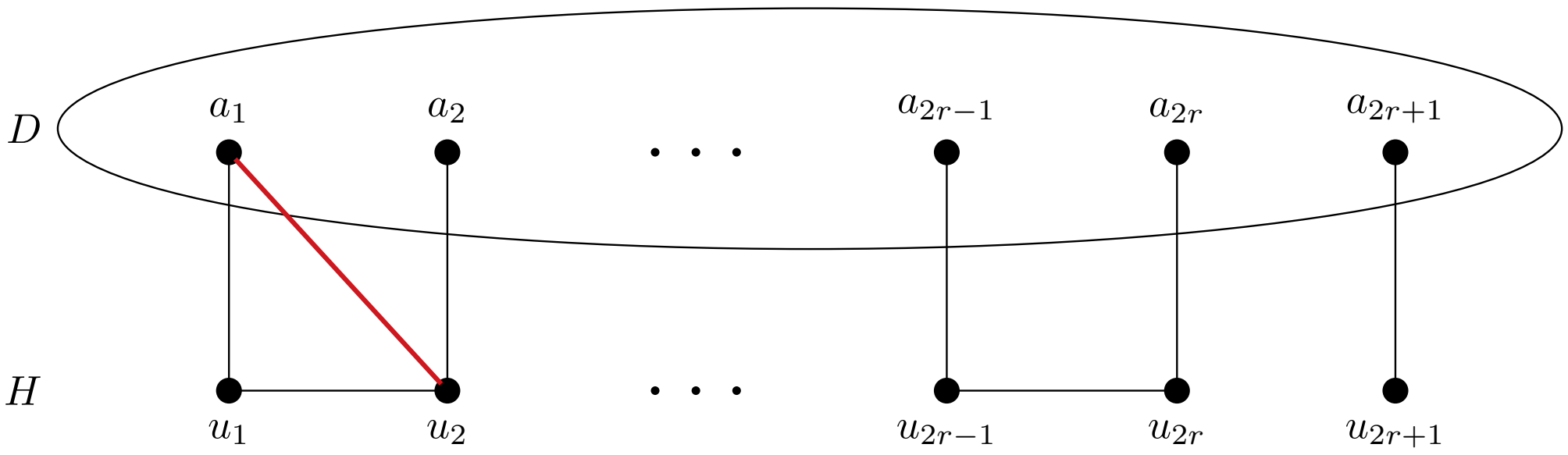

\begin{example}\label{ex-2.21}
For each \(k\ge2\), let \(D=\{a_1,\ldots,a_k\}\) be a clique.
Attach a leaf \(u_i\) to each \(a_i\) and add the edges
\(u_{2i-1}u_{2i}\) for \(1\le i\le\lfloor\frac{k}{2}\rfloor\).
The graph \(G\) has order \(2k\). Let \(H=G-D\). If \(k\) is even,
then \(H\) consists of \(\frac{k}{2}\) disjoint edges. Each
contributes one to \(b(H)\) and zero to \(o(H)\), so
\[
 o(H)+2b(H)=2c(H)-o(H)=2\cdot\frac{k}{2}=k .
\]
If \(k\) is odd, there are \(\frac{k-1}{2}\) disjoint edges and
one isolated vertex. In this case \(o(H)=1\) and
\(c(H)=\frac{k-1}{2}+1\), whence
\[
 o(H)+2b(H)=1+2\cdot\frac{k-1}{2}
 =2\left(\frac{k-1}{2}+1\right)-1=k .
\]
Every vertex of \(H\) has exactly one neighbor in \(D\), every
vertex of \(D\) has exactly one neighbor in \(H\), and \(H\)
contains no path of length two. By Theorem~\ref{thm-2.16}, \(G\)
has no OST. Adding the edge \(a_1u_2\) leaves \(H\)
unchanged but violates condition (i) of Theorem~\ref{thm-2.16}.
The resulting graph has an OST. In Figure~\ref{fig-2.2},
the oval encloses the clique \(D\) and the added edge \(a_1u_2\)
appears in red.
\end{example}

\section{Proofs of Theorem~\ref{thm-2.2} and Remark~\ref{rem-2.3}}\label{sec-3}

Throughout this section, let \(G\) be a graph of even order
\(n\ge8\) with \(\delta(G)\ge d\), where \(d=\frac{n}{2}-1\).
Thus \(n=2d+2\) and \(d\ge3\). A subtree \(T\) of \(G\)
\emph{covers} a set \(S\subseteq V(G)\) if \(S\subseteq V(T)\).
We do not require \(T\) to be induced.

In Sections~\ref{subsec-3.1} and~\ref{subsec-3.2}, we assume
that \(G\) is connected and has no OST.
We first show in Lemma~\ref{lem-3.1} that there exists an edge
\(xy\in E(G)\) such that \(\N(x)\cap\N(y)=\varnothing\).
Consequently, the edges incident with \(x\) or \(y\) form a
double star \(\ds\) with central edge \(xy\), and
\[
   \card{V(\ds)}=\dt_G(x)+\dt_G(y)\ge2\delta(G)\ge n-2.
\]
We consider the cases \(\card{V(\ds)}\ge n-1\) and
\(\card{V(\ds)}=n-2\) in Lemmas~\ref{lem-3.2}
and~\ref{lem-3.3}, respectively.

In the figures below, ovals represent vertex sets and dots
indicate omitted vertices and their incident edges. In the
tree constructions, we retain the solid black edges, delete
the dashed edges and add the red edges.

\Needspace{8\baselineskip}
\subsection{Reduction to a double star}\label{subsec-3.1}

Zheng and Wu~\cite{ZW} observed that attaching two new leaves
to the same vertex of an odd tree yields another odd tree.
In the proof of the following lemma, we apply this observation
to an odd subtree of maximum order among those that cover the
closed neighborhood of some vertex of \(G\).

\begin{lemma}\label{lem-3.1}
If \(G\) is connected and has no OST, then some edge
\(xy\) of \(G\) satisfies \(\N(x)\cap\N(y)=\varnothing\).
\end{lemma}

\begin{proof}
Suppose, to the contrary, that \(\N(x)\cap\N(y)\ne\varnothing\)
for every \(xy\in E(G)\).

\begin{claim}\label{clm-3.1}
There is an odd subtree of \(G\) covering \(\N[v]\) for some \(v\in V(G)\).
\end{claim}

\begin{proof}[Proof of Claim~\ref{clm-3.1}]
Choose \(v\in V(G)\) with \(\dt_G(v)=\delta(G)=k\) and let
\(X=\N(v)\). If \(k\) is odd, the star with center \(v\) and
leaf set \(X\) suffices.
Suppose that \(k\) is even. Since \(n-1\) is odd, \(k\le n-2\).
Let \(Y=V(G)\sm\N[v]\). Then \(\card Y=n-k-1\ge1\).
Since \(G\) is connected and \(\dt_Y(v)=0\), we have
\(\ed(X,Y)\ge1\). Choose an edge \(ac\) with \(a\in X\)
and \(c\in Y\). As \(va\in E(G)\), our assumption implies that
\(\dt_X(a)=\card{\N(v)\cap\N(a)}\ge1\).

Choose \(b\in\N_X(a)\). In the star with center \(v\) and
leaf set \(X\), delete \(vb\) and add
\(ab\) and \(ac\) (see Figure~\ref{fig-3.1}). The resulting
tree \(T\) has vertex set \(\N[v]\cup\set c\), with
\(\dt_T(v)=k-1\) and \(\dt_T(a)=3\). Since \(k\) is even
and all other vertices are leaves, \(T\) is an odd tree
covering \(\N[v]\).
\end{proof}

\begin{figure}[!htbp]
\centering
\begin{tikzpicture}[illustration]
  \coordinate (v) at (-1.45,-2.58);
  \coordinate (a) at (2.04,0);
  \coordinate (b) at (-.12,0);
  \coordinate (c) at (5.49,0);
  \coordinate (l) at (-5.06,0);
  \coordinate (r) at (-2.40,0);
  \draw[region] (-1.40,0) ellipse [x radius=4.53,y radius=.84];
  \draw[region] (5.49,0) ellipse [x radius=1.02,y radius=.84];
  \node[above=4pt] at (-1.40,.84) {\(X=\N(v)\)};
  \node[above=4pt] at (5.49,.84) {\(Y\)};
  \draw[treeedge] (l)--(v)--(r) (v)--(a);
  \draw[formeredge] (v)--(b);
  \draw[fresh] (a)--(b);
  \draw[fresh] (a)--(c);
  \pointat{l} \pointat{r}
  \hcontinuation{-3.73}{0}
  \namedpoint{a}{above}{a}
  \namedpoint{b}{above}{b}
  \namedpoint{c}{above}{c}
  \namedpoint{v}{below}{v}
\end{tikzpicture}
\caption{An odd tree covering \(\N[v]\) for even \(k\).}
\label{fig-3.1}
\end{figure}
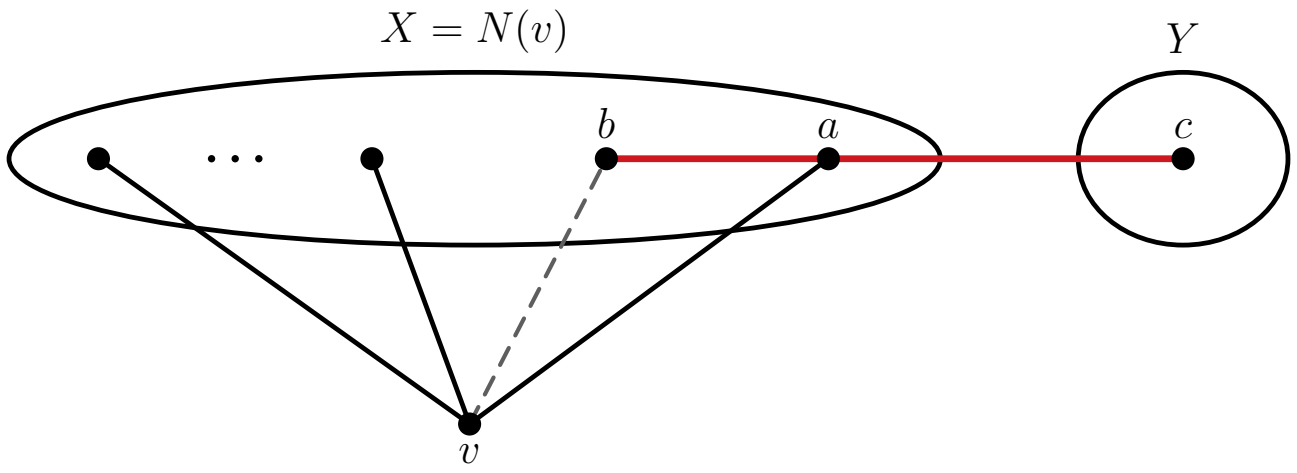

By Claim~\ref{clm-3.1}, we may choose \(T\) of maximum order
among all odd subtrees of \(G\) that cover a closed neighborhood. Fix a vertex \(v\)
with \(\N[v]\subseteq V(T)\). Here \(v\) need not have minimum
degree. Let \(S=V(T)\),
\(R=V(G)\sm S\) and \(r=\card R\).

Since \(G\) has no OST, \(r>0\). Both \(n\) and
\(\card S\) are even, so \(r=n-\card S\) is even. Moreover,
\(\card S\ge\dt_G(v)+1\ge d+1\), whence
\(2\le r=n-\card S\le2d+2-(d+1)=d+1\).

\begin{claim}\label{clm-3.2}
Every vertex of \(S\) has at most one neighbor in \(R\),
and \(r\in\set{2,d,d+1}\).
\end{claim}

\begin{proof}[Proof of Claim~\ref{clm-3.2}]
If some \(u\in S\) had two neighbors in \(R\), attaching both
to \(u\) as leaves would yield an odd tree of order \(\card S+2\)
covering \(\N[v]\), contrary to the choice of \(T\).
Thus \(\dt_R(u)\le1\) for every \(u\in S\). Since
\(\N[v]\subseteq S\), we also have \(\dt_R(v)=0\). Hence
\begin{equation}\label{e-2}
   \ed(S,R)=\sum_{u\in S}\dt_R(u)
   \le\card S-1=2d+1-r.
\end{equation}
For every \(u\in R\), we have
\(\dt_S(u)=\dt_G(u)-\dt_R(u)\ge d-(r-1)=d-r+1\).
By~\eqref{e-2},
\[
   r(d-r+1)\le\sum_{u\in R}\dt_S(u)
   =\ed(S,R)\le2d+1-r.
\]
Adding \(r-2d\) to both sides, we obtain
\[
   (r-2)(d-r)=rd-r^2+2r-2d=r(d-r+1)+r-2d\le1.
\]
If \(4\le r\le d-1\), then \((r-2)(d-r)\ge2\), a contradiction.
Since \(r\) is even and \(2\le r\le d+1\), we conclude that
\(r\in\set{2,d,d+1}\).
\end{proof}

We now rule out the three possibilities for \(r\) in Claim~\ref{clm-3.2}.

\begin{case}\label{case-3.1}
\(r=2\).
\end{case}

Let \(R=\set{a,b}\). If \(ab\notin E(G)\), then by~\eqref{e-2},
\[
   2d\le\dt_G(a)+\dt_G(b)=\ed(S,R)\le2d-1,
\]
a contradiction. Thus \(ab\in E(G)\). By assumption, \(a\) and
\(b\) have a common neighbor \(u\). Then \(u\in S\) and
\(\dt_R(u)=2\), contrary to Claim~\ref{clm-3.2}.

\Needspace{5\baselineskip}
\begin{case}\label{case-3.2}
\(r=d\).
\end{case}

Every \(u\in R\) satisfies \(\dt_S(u)\ge d-r+1=1\).
By~\eqref{e-2},
\[
   \sum_{u\in R}\dt_S(u)=\ed(S,R)\le2d+1-r=d+1<2r.
\]
Hence \(\dt_S(u)=1\) for some \(u\in R\). Let \(\N_S(u)=\set a\).
By Claim~\ref{clm-3.2}, \(\N_R(a)=\set u\).
Thus \(\N(u)\sm\set a\subseteq R\) and
\(\N(a)\sm\set u\subseteq S\). Since \(S\cap R=\varnothing\),
we have \(\N(u)\cap\N(a)=\varnothing\), contrary to our
assumption on the edge \(ua\).

\Needspace{7\baselineskip}
\begin{case}\label{case-3.3}
\(r=d+1\).
\end{case}

Since \(r\) is even, \(d\) is odd. By~\eqref{e-2},
\(\ed(S,R)\le2d+1-r=d<r\). Hence \(\dt_S(u)=0\) for some
\(u\in R\). Since \(d\le\dt_G(u)=\dt_R(u)\le r-1=d\),
we have \(\N[u]=R\). The star on \(R\) with center \(u\)
is therefore an odd tree covering \(\N[u]\).

Since \(G\) is connected, there is an edge \(ab\) with \(a\in S\)
and \(b\in R\). As \(\dt_S(u)=0\), we have \(b\ne u\).
By assumption, \(a\) and \(b\) have a common neighbor \(a'\).
Since \(\N_R(a)=\set b\) by Claim~\ref{clm-3.2}, we have
\(a'\in S\). Attaching \(a\) and \(a'\) to \(b\) as leaves
increases its degree from \(1\) to \(3\). The resulting odd tree covers
\(\N[u]\) and has order \(r+2=d+3>d+1=n-r=\card S\),
contrary to the choice of \(T\).

Since all three cases lead to a contradiction, there exists
an edge \(xy\in E(G)\) such that
\(\N(x)\cap\N(y)=\varnothing\). This completes the proof.
\end{proof}

\textcolor{blue}{Fix any edge \(xy\) as in Lemma~\ref{lem-3.1} and let}
\(A=\N(x)\sm\set y\) and \(B=\N(y)\sm\set x\). The edges
incident with \(x\) or \(y\) form a double star \(\ds\) with
central edge \(xy\) and leaf set \(D=A\cup B\). We refer to
\(A\) and \(B\) as the two sides of \(\ds\).

Let \(C=V(G)\sm(D\cup\set{x,y})\) be the set of vertices
not covered by \(\ds\). Clearly, no vertex of \(C\) is adjacent
to either \(x\) or \(y\). Since \(\card A=\dt_G(x)-1\ge d-1\)
and \(\card B=\dt_G(y)-1\ge d-1\), we have
\[
   \card C=n-\dt_G(x)-\dt_G(y)
   =2d-\card A-\card B\le2d-2(d-1)=2.
\]

In the constructions below, moving a leaf \(p\) to a vertex
\(u\) means replacing the edge joining \(p\) to its center
by \(pu\). If we move \(a\) leaves from \(A\) and \(b\) leaves
from \(B\) without making any other changes at \(x\) or \(y\),
then the resulting tree \(T\) satisfies
\(\dt_T(x)=1+\card A-a\) and \(\dt_T(y)=1+\card B-b\).
Both degrees are odd if and only if
\(a\equiv\card A\pmod2\) and \(b\equiv\card B\pmod2\).

\begin{lemma}\label{lem-3.2}
Suppose that \(\card C\le1\). Then one of the following holds.
\begin{enumerate}
\setlength{\itemsep}{2pt}
\setlength{\parskip}{0pt}
\item[\normalfont (i)]
\(G\) is bipartite with both parts of even cardinality.

\item[\normalfont (ii)]
\(C=\varnothing\), \(4\mid n\) and \(G\cong B_{\frac{n}{2}}\).
\end{enumerate}
\end{lemma}

\begin{proof}
We distinguish two cases according to \(\card C\).

\begin{case}\label{case-3.4}
\(C=\varnothing\).

Since \(\card A+\card B=2d\), we have
\(\card A\equiv\card B\pmod2\). If both \(\card A\) and
\(\card B\) were even, the two centers of \(\ds\) would have
odd degrees \(\card A+1\) and \(\card B+1\), respectively.
Then \(\ds\) would be an OST of \(G\).
Hence \(\card A\equiv\card B\equiv1\pmod2\).

\begin{claim}\label{clm-3.3}
If \(G[A]\) or \(G[B]\) contains an edge, then
\(\ed(A,B)=0\).
\end{claim}

\begin{proof}[Proof of Claim~\ref{clm-3.3}]
The set \(\set{x,y}\) is a dominating clique of \(G\), and
each vertex of \(D\) has a unique neighbor in \(\set{x,y}\).
Thus condition~(iii) of Theorem~\ref{thm-2.16} takes the form
\(\dt_A(u)\dt_B(u)=0\)
for every $u\in D$. To verify this directly, suppose that some \(u\in D\) has
neighbors \(p\in A\) and \(q\in B\). Moving \(p\) and \(q\)
to \(u\) in \(\ds\) yields a spanning tree \(T\) with
\(\dt_T(x)=\card A\), \(\dt_T(y)=\card B\) and \(\dt_T(u)=3\).
All three degrees are odd, and all other vertices are leaves.
Thus \(T\) is an OST of \(G\), a contradiction.

By symmetry, we may assume that \(E(G[A])\ne\varnothing\).
Let \(I=\set{a\in A:\dt_A(a)>0}\). For every \(a\in I\),
we have \(\dt_B(a)=0\) and \(\set a\cup\N_A(a)\subseteq I\).
Since \(\card B\ge d-1\),
\[
   d\le\dt_G(a)=1+\dt_A(a)\le\card I\le\card A
   =2d-\card B\le2d-(d-1)=d+1.
\]
As \(I\ne\varnothing\), we have
\(\card{A\sm I}=\card A-\card I\le(d+1)-d=1\).

If \(\ed(A,B)>0\), choose \(b\in B\) with \(\dt_A(b)>0\).
Then \(\dt_B(b)=0\). Since no vertex of \(I\) has a neighbor
in \(B\), we have \(\N_A(b)\subseteq A\sm I\). Hence
\[
   d-1\le\dt_G(b)-1=\dt_A(b)\le\card{A\sm I}\le1,
\]
contrary to \(d\ge3\). This proves the claim.
\end{proof}

If both \(A\) and \(B\) are independent, then \(A\cup\set y\)
and \(B\cup\set x\) form a bipartition of \(G\). Both parts
have even cardinality, so (i) holds.

Otherwise, \(\ed(A,B)=0\) by Claim~\ref{clm-3.3}.
For every \(a\in A\), we have
\(d\le\dt_G(a)=1+\dt_A(a)\le\card A\). Similarly,
\(d\le\dt_G(b)=1+\dt_B(b)\le\card B\) for every \(b\in B\).
Since \(\card A+\card B=2d\), we have \(\card A=\card B=d\),
with equality throughout both chains of inequalities.
Thus \(\dt_A(a)=d-1\) for every \(a\in A\) and
\(\dt_B(b)=d-1\) for every \(b\in B\).
The graphs \(G[A\cup\set x]\) and \(G[B\cup\set y]\) are
therefore copies of \(K_{d+1}\) joined by the single edge \(xy\).
Since \(d+1=\frac{n}{2}\), we have \(G\cong B_{\frac{n}{2}}\).
Moreover, \(d=\card A\) is odd, so \(n=2(d+1)\equiv0\pmod4\).
Thus (ii) holds.
\end{case}

\begin{case}\label{case-3.5}
\(C=\set z\).

Let \(U=\N(z)\). Since \(z\) is adjacent to neither \(x\) nor
\(y\), we have \(U\subseteq D\) and \(\card U=\dt_G(z)\ge d\).
As \(\card A+\card B=2d-1\) and
\(\min\set{\card A,\card B}\ge d-1\), we have
\(\set{\card A,\card B}=\set{d-1,d}\).
Interchanging \(x\) and \(y\) if necessary, we may assume that
\(\card A\) is odd and \(\card B\) is even.

\begin{claim}\label{clm-3.4}
We have \(A\subseteq U\) and \(\N(p)\cap U=\varnothing\)
for every \(p\in A\).
\end{claim}

\begin{proof}[Proof of Claim~\ref{clm-3.4}]
Suppose that some \(u\in U\) has a neighbor \(p\in A\).
Move \(p\) from \(x\) to \(u\) in \(\ds\) and attach \(z\)
to \(u\) as a leaf. The resulting spanning tree \(T\) satisfies
\(\dt_T(x)=\card A\), \(\dt_T(y)=1+\card B\) and
\(\dt_T(u)=3\). These degrees are odd, and all other vertices
are leaves. Thus \(T\) is an OST of \(G\),
a contradiction. Hence \(\dt_A(u)=0\) for every \(u\in U\),
or equivalently,
\(\N(p)\cap U=\varnothing\) for every \(p\in A\).

If \(p\in A\sm U\), then \(p\) is adjacent to neither \(y\)
nor \(z\). Thus
\(\N(p)\subseteq\set x\cup\bigl(D\sm(U\cup\set p)\bigr)\),
and so
\[
   d\le\dt_G(p)\le1+(\card D-\card U-1)
   =\card D-\card U\le(2d-1)-d=d-1,
\]
a contradiction. Hence \(A\subseteq U\).
\end{proof}

By Claim~\ref{clm-3.4}, \(A\) is independent and
\(\N(p)=\set{x,z}\cup\bigl(\N(p)\cap(B\sm U)\bigr)\)
for every \(p\in A\). In particular,
\begin{equation}\label{e-3}
   \card{\N(p)\cap(B\sm U)}=\dt_G(p)-2\ge d-2.
\end{equation}

\begin{claim}\label{clm-3.5}
The set \(B\) is independent.
\end{claim}

\begin{proof}[Proof of Claim~\ref{clm-3.5}]
Suppose, to the contrary, that \(E(G[B])\ne\varnothing\).
If \(d=3\), then \(\card A=3\) and \(\card B=2\). Write
\(B=\set{s,t}\), so \(st\in E(G)\). By~\eqref{e-3}, every
vertex of \(A\) has a neighbor in \(B\). Hence one of \(s,t\),
say \(t\), has two neighbors \(p,q\in A\). Write \(A=\set{p,q,r}\).
Take the path \(xpt\) and attach \(y,r\) to \(x\), \(z\) to \(p\)
and \(s,q\) to \(t\). The edge \(pz\) exists by
Claim~\ref{clm-3.4}. This is a spanning tree with three vertices
of degree three and five leaves, a contradiction.

We may now assume that \(d\ge4\).
We first find two disjoint paths \(stp\) and \(qrz\) with
\(s,t,q\in B\) and \(p,r\in A\). Once \(p\) is fixed, we can
choose \(r\in A\sm\set p\) since \(\card A\ge d-1\ge3\).
By Claim~\ref{clm-3.4}, every such \(r\) is adjacent to \(z\).

\Needspace{6\baselineskip}
\begin{subcase}\label{subcase-3.5.1}
\(U=A\).

Since \(d\le\card U=\card A\le d\), we have \(\card A=d\)
and \(\card B=d-1\). As \(\card A\) is odd and \(d\ge4\),
we have \(d\ge5\). Choose \(st\in E(G[B])\). Since \(t\notin U\),
\[
   \dt_A(t)=\dt_G(t)-1-\dt_B(t)
   \ge d-1-(\card B-1)=d-\card B=1.
\]
Choose \(p\in\N_A(t)\) and \(r\in A\sm\set p\).
By~\eqref{e-3}, \(\dt_B(r)\ge d-2\ge3\), so we may
choose \(q\in\N_B(r)\sm\set{s,t}\).
\end{subcase}

\Needspace{6\baselineskip}
\begin{subcase}\label{subcase-3.5.2}
\(A\subsetneq U\).

Choose \(s\in U\cap B\). By Claim~\ref{clm-3.4},
\(\dt_A(s)=0\). Thus \(\N(s)\sm B=\set{y,z}\) and
\(\dt_B(s)=\dt_G(s)-2\ge d-2\).
By~\eqref{e-3}, every vertex of \(A\) has at least \(d-2\)
neighbors in \(B\). Hence
\[
   \card{\set{v\in B:\dt_A(v)=0}}
   \le\card B-(d-2)\le d-(d-2)=2.
\]
One of these vertices is \(s\). Thus at most one neighbor of
\(s\) in \(B\) has no neighbor in \(A\). Since
\(\dt_B(s)\ge d-2\ge2\), we may choose
\(t\in\N_B(s)\) with \(\dt_A(t)\ge1\).
Choose \(p\in\N_A(t)\) and \(r\in A\sm\set p\).
By~\eqref{e-3}, \(\card{\N(r)\cap(B\sm U)}\ge d-2\ge2\).
Since \(s\in U\), we may choose \(q\in\N(r)\cap(B\sm U)\)
with \(q\notin\set{s,t}\).
\end{subcase}

\Needspace{7\baselineskip}
In both subcases, \(stp\) and \(qrz\) are disjoint paths.
As in Figure~\ref{fig-3.2}, let \(T\) be the spanning subgraph
of \(G\) with edge set
\[
   E(T)=\bigl(E(\ds)\sm\set{xp,ys,yq}\bigr)
   \cup\set{tp,ts,rq,rz}.
\]
Deleting \(xp\), \(ys\) and \(yq\) from \(\ds\)
isolates \(p\), \(s\) and \(q\), respectively. The vertices
\(t\) and \(r\) remain adjacent to \(y\) and \(x\), respectively.
The four new edges attach \(p,s\) to \(t\) and \(q,z\) to \(r\)
as leaves. Thus \(T\) is a spanning tree with
\(\dt_T(t)=\dt_T(r)=3\), \(\dt_T(x)=1+\card A-1=\card A\)
and \(\dt_T(y)=1+\card B-2=\card B-1\). Since \(\card A\)
is odd and \(\card B\) is even, all four degrees are odd.
All remaining vertices are leaves, so \(T\) is an OST of \(G\), a contradiction.
\end{proof}

\begin{figure}[!hbpt]
\centering
\begin{tikzpicture}[illustration,y=9.5mm]
  \sides{A}{B}
  \coordinate (p) at (-5,1.83);
  \coordinate (r) at (-5,-1.83);
  \coordinate (t) at (5,1.83);
  \coordinate (s) at (5,.82);
  \coordinate (q) at (5,-1.83);
  \coordinate (l) at (-5,.82);
  \coordinate (j) at (-5,-.84);
  \coordinate (k) at (5,-.84);
  \coordinate (z) at (0,-3.14);
  \draw[region] (z) ellipse [x radius=1.02,y radius=.63];
  \node[right=4pt] at (1.02,-3.14) {\(C\)};
  \draw[treeedge] (l)--(x)--(j) (x)--(r) (t)--(y)--(k);
  \draw[formeredge] (x)--(p) (s)--(y)--(q);
  \draw[fresh] (t)--(p);
  \draw[fresh] (t)--(s);
  \draw[fresh] (r)--(q);
  \draw[fresh] (r)--(z);
  \vcontinuation{-5}{0}
  \vcontinuation{5}{0}
  \pointat{l} \pointat{j} \pointat{k}
  \namedpoint{p}{left}{p} \namedpoint{r}{left}{r}
  \namedpoint{t}{right}{t} \namedpoint{s}{right}{s}
  \namedpoint{q}{right}{q} \namedpoint{z}{below}{z}
  \showcenters
\end{tikzpicture}
\caption{Extending the double star to \(z\).}
\label{fig-3.2}
\end{figure}
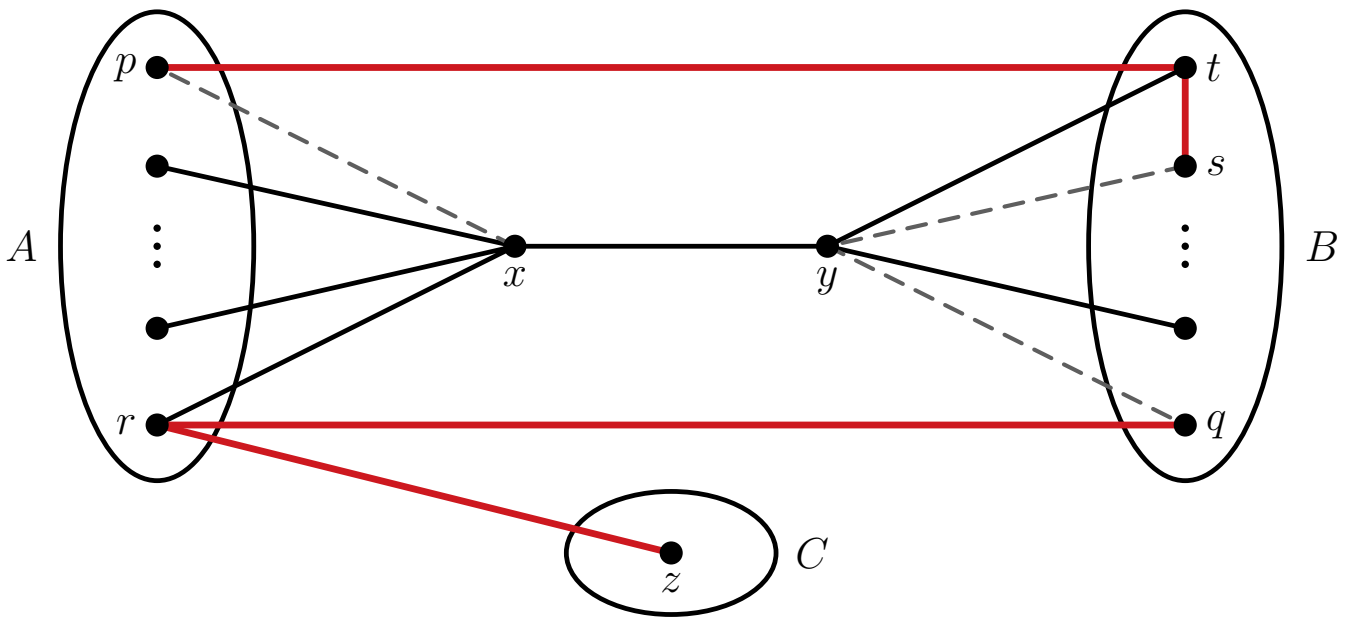

If \(u\in B\cap U\), then \(\dt_A(u)=0\) by Claim~\ref{clm-3.4}
and \(\dt_B(u)=0\) by Claim~\ref{clm-3.5}. Hence
\(\N(u)=\set{y,z}\), contrary to \(\dt_G(u)\ge d\ge3\).
Thus \(B\cap U=\varnothing\). Since \(A\subseteq U\subseteq A\cup B\),
we have \(U=A\).
Since \(A\) and \(B\) are independent and \(\N(z)=A\),
the sets \(A\cup\set y\) and \(B\cup\set{x,z}\) form a
bipartition of \(G\) with
\(\card A+1\equiv\card B+2\equiv0\pmod2\).
\end{case}

Thus Case~\ref{case-3.4} yields (i) or (ii), whereas
Case~\ref{case-3.5} yields (i).
\end{proof}

\subsection{Two uncovered vertices}\label{subsec-3.2}

For the double star \(\ds\) of Section~\ref{subsec-3.1},
it remains to consider \(C=\set{z,w}\). Since
\(\card A+\card B=2d-2\) and
\(\min\set{\card A,\card B}\ge d-1\), we have
\(\card A=\card B=\ell\), where \(\ell=d-1\ge2\).

Let \(U=\N_D(z)\) and \(W=\N_D(w)\). Since
\(\N(z)\subseteq D\cup\set w\) and \(\N(w)\subseteq D\cup\set z\),
the minimum degree bound implies
\[
   \min\set{\card U,\card W}\ge
   \begin{cases}
      d-1=\ell, & zw\in E(G),\\
      d=\ell+1, & zw\notin E(G).
   \end{cases}
\]
Every \(u\in D\) is adjacent to exactly one of \(x\) and \(y\).
Since \(\dt_C(u)\le2\), we have
\begin{equation}\label{e-4}
   \dt_D(u)=\dt_G(u)-1-\dt_C(u)
   \ge d-1-\dt_C(u)=\ell-\dt_C(u)\ge\ell-2.
\end{equation}

For distinct \(p,q\in D\), write \(\ds-\set{p,q}\) for \(\ds\)
with the leaves \(p\) and \(q\) deleted.

\begin{prop}\label{prop-3.1}
Suppose that \(zw\in E(G)\). For \(S\in\set{U,W}\), let
\(u,p\in S\) be distinct and let \(q\in\N_D(u)\sm\set p\).
Then \(p\) and \(q\) lie on opposite sides of \(\ds\) if
\(\ell\) is even and on the same side if \(\ell\) is odd.
\end{prop}

\begin{figure}[!htbp]
\centering
\begin{tikzpicture}[illustration]
  \sides{A_0}{B_0}
  \coordinate (u) at (-5,1.82);
  \coordinate (q) at (-5,3.94);
  \coordinate (p) at (5,3.94);
  \coordinate (z) at (-.94,2.14);
  \coordinate (w) at (.94,2.14);
  \coordinate (l) at (-5,-1.82);
  \coordinate (b) at (5,1.82);
  \coordinate (r) at (5,-1.82);
  \draw[region] (0,2.14) ellipse [x radius=1.85,y radius=.74];
  \node[below=4pt] at (0,1.40) {\(C\)};
  \draw[treeedge] (u)--(x)--(l) (b)--(y)--(r);
  \draw[fresh] (u)--(q);
  \draw[fresh] (u)--(z);
  \draw[fresh] (z)--(w);
  \draw[fresh] (z) to[out=44,in=180] (p);
  \vcontinuation{-5}{0} \vcontinuation{5}{0}
  \pointat{l} \pointat{b} \pointat{r}
  \namedpoint{u}{left}{u}
  \namedpoint{z}{below}{z} \namedpoint{w}{below}{w}
  \namedpoint{p}{above}{p} \namedpoint{q}{above}{q}
  \showcenters
\end{tikzpicture}
\caption{Attaching \(z\) and \(w\) along the path \(uzw\).}
\label{fig-3.3}
\end{figure}
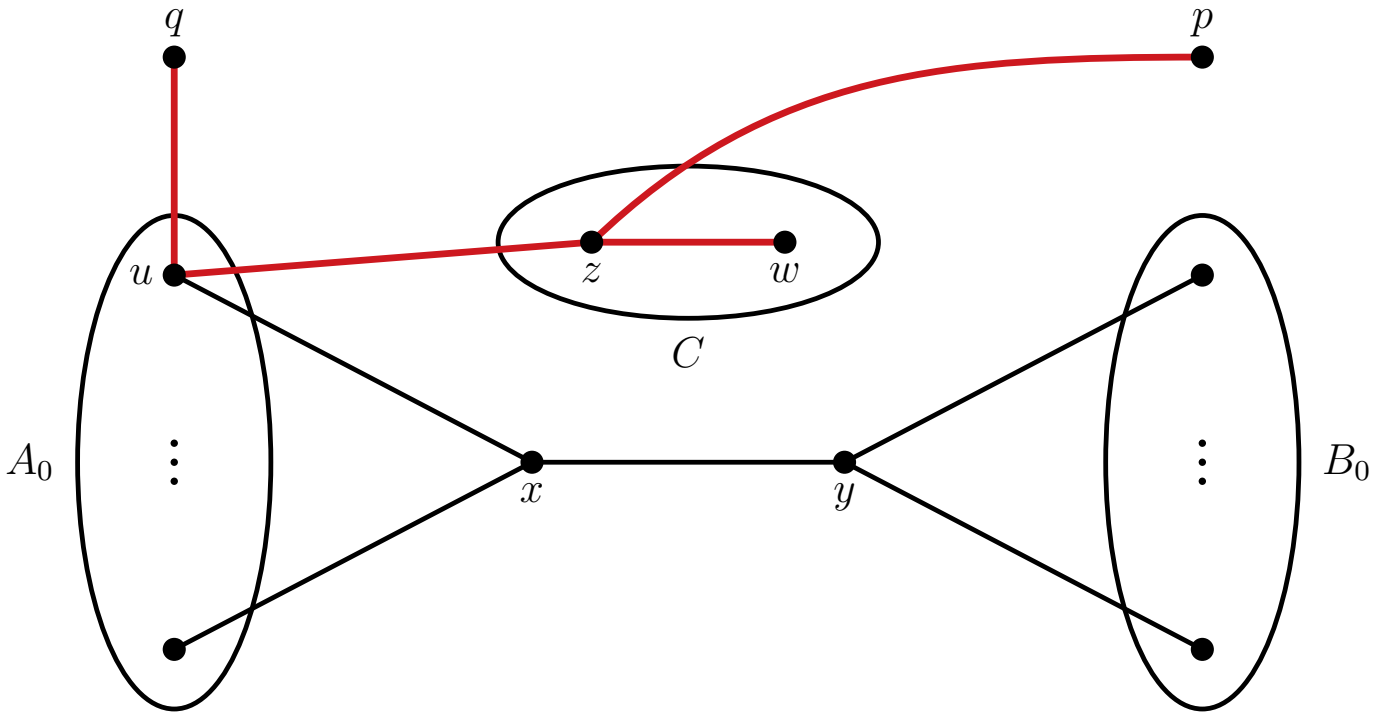

\begin{proof}
By symmetry, we may assume that \(S=U\) and \(u\in A\).
Let \(A_0=A\sm\set{p,q}\) and \(B_0=B\sm\set{p,q}\).
Suppose that the assertion fails. If \(\ell\) is even, then
\(p\) and \(q\) lie on the same side, so
\(\set{\card{A_0},\card{B_0}}=\set{\ell-2,\ell}\).
If \(\ell\) is odd, then \(p\) and \(q\) lie on opposite
sides, so \(\card{A_0}=\card{B_0}=\ell-1\).
In either case, both \(\card{A_0}\) and \(\card{B_0}\) are even.

Since \(u,p\in U\), we have \(uz,zp\in E(G)\).
As in Figure~\ref{fig-3.3}, define a spanning subgraph \(T\)
of \(G\) by
\[
   E(T)=E(\ds-\set{p,q})\cup\set{uz,zw,zp,uq}.
\]
Since \(u\in A_0\), the path \(uzw\) meets \(\ds-\set{p,q}\)
only at \(u\).
Attaching \(p\) to \(z\) and \(q\) to \(u\) as leaves
therefore yields a spanning tree \(T\) with
\(\dt_T(u)=\dt_T(z)=3\). The two centers have odd degrees
\(\dt_T(x)=1+\card{A_0}\) and \(\dt_T(y)=1+\card{B_0}\).
All remaining vertices are leaves, so \(T\) is an OST of \(G\), a contradiction.
\end{proof}

\begin{prop}\label{prop-3.2}
Suppose that \(\ell\) is odd. Let \(u\in U\) and \(v\in W\)
be distinct, and let \(q\in\N_D(u)\) and \(p\in\N_D(v)\).
If \(p\) and \(q\) lie on opposite sides of \(\ds\), then
\((q,p)=(v,u)\).
\end{prop}

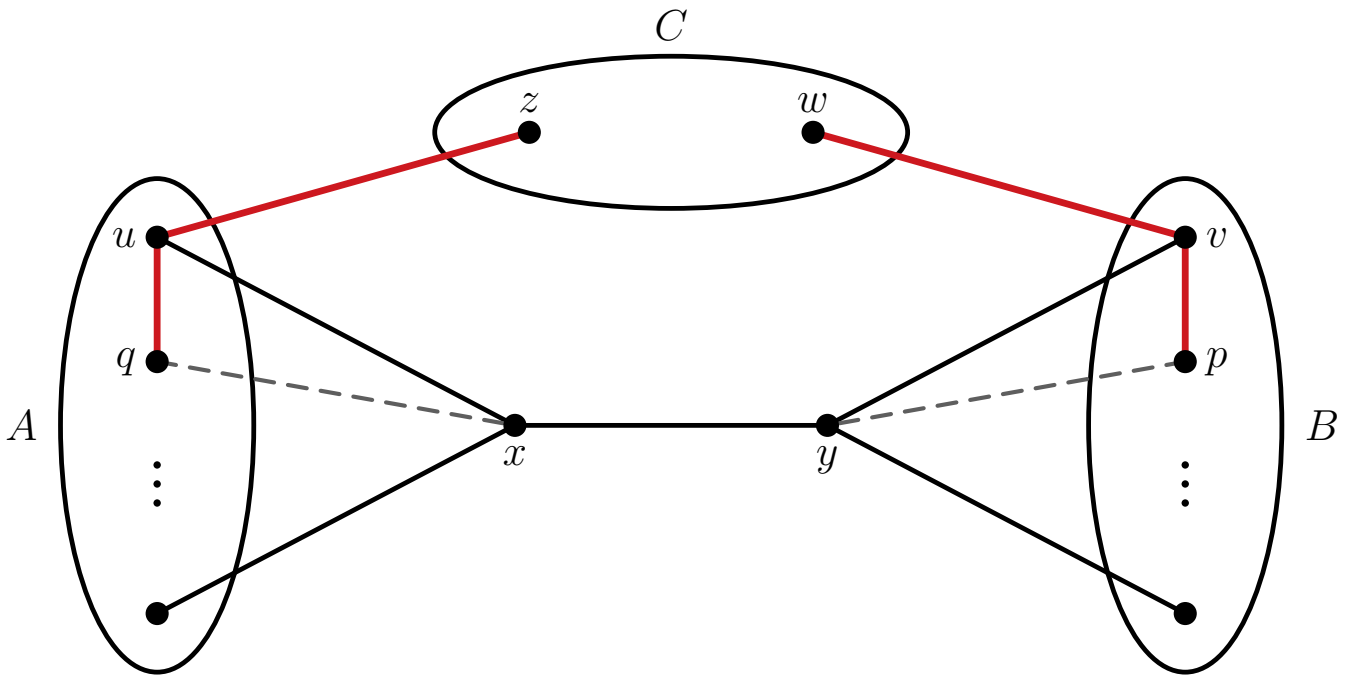
\begin{figure}[!htbp]
\centering
\begin{tikzpicture}[illustration]
  \sides{A}{B}
  \coordinate (u) at (-5,1.83);
  \coordinate (v) at (5,1.83);
  \coordinate (q) at (-5,.62);
  \coordinate (p) at (5,.62);
  \coordinate (l) at (-5,-1.83);
  \coordinate (r) at (5,-1.83);
  \coordinate (z) at (-1.38,2.85);
  \coordinate (w) at (1.38,2.85);
  \draw[region] (0,2.85) ellipse [x radius=2.30,y radius=.74];
  \node[above=3pt] at (0,3.59) {\(C\)};
  \draw[treeedge] (u)--(x)--(l) (v)--(y)--(r);
  \draw[formeredge] (q)--(x) (p)--(y);
  \draw[fresh] (u)--(z);
  \draw[fresh] (v)--(w);
  \draw[fresh] (u)--(q);
  \draw[fresh] (v)--(p);
  \vcontinuation{-5}{-.57} \vcontinuation{5}{-.57}
  \pointat{l} \pointat{r}
  \namedpoint{u}{left}{u} \namedpoint{v}{right}{v}
  \namedpoint{q}{left}{q} \namedpoint{p}{right}{p}
  \namedpoint{z}{above}{z} \namedpoint{w}{above}{w}
  \showcenters
\end{tikzpicture}
\caption{Attaching \(z\) and \(w\) to distinct vertices.}
\label{fig-3.4}
\end{figure}

\begin{proof}
Suppose that \(p\) and \(q\) lie on opposite sides of \(\ds\)
and that \((q,p)\ne(v,u)\).
Let \(T\) be the spanning subgraph of \(G\) with edge set
\[
   E(T)=E(\ds-\set{p,q})\cup\set{uq,vp,uz,vw}.
\]
Since \(q\ne u\) and \(p\ne v\), deleting \(p\) and \(q\)
removes both \(u\) and \(v\) only when \((q,p)=(v,u)\),
in which case \(uq=vp\). Thus \(uq\) and \(vp\) are distinct,
and at least one of \(u\) and \(v\) retains its edge to a center.

If \(q\ne v\) and \(p\ne u\), then \(u\) and \(v\) retain
their edges to the centers. The edges \(uq\) and \(vp\)
reattach \(q\) and \(p\) as leaves at \(u\) and \(v\),
respectively. Figure~\ref{fig-3.4} illustrates this case
with \(u,q\in A\) and \(v,p\in B\).

If \(q=v\), then \(p\ne u\), and the edges \(uq\) and \(vp\)
form the path \(uvp\), which meets \(\ds-\set{p,q}\) only
at \(u\). If \(p=u\), then \(q\ne v\), and the same two
edges form the path \(vuq\), which meets \(\ds-\set{p,q}\)
only at \(v\).

In all three cases, adding \(uq\) and \(vp\) to
\(\ds-\set{p,q}\) yields a tree on \(V(\ds)\) in which
both \(u\) and \(v\) have degree two. The edges \(uz\) and
\(vw\) attach \(z\) and \(w\) as leaves at \(u\) and \(v\),
respectively. Thus \(T\) is a spanning tree with
\(\dt_T(u)=\dt_T(v)=2+1=3\).
Each center loses one leaf since \(p\) and \(q\) lie on opposite
sides. Hence \(\dt_T(x)=\dt_T(y)=1+(\ell-1)=\ell\).
As \(\ell\) is odd and all other vertices are leaves,
\(T\) is an OST, a contradiction.
\end{proof}

\begin{lemma}\label{lem-3.3}
Suppose that \(\card C=2\) and \(G\not\cong G'\). Then \(\ell\) is
even and \(G\) is bipartite with both parts of even size.
\end{lemma}

\begin{proof}
We first determine the bipartition of \(G\) for even \(\ell\).

\begin{claim}\label{clm-3.6}
If \(\ell\) is even, then \(zw\in E(G)\),
\(\set{U,W}=\set{A,B}\) and both \(A\) and \(B\) are independent.
\end{claim}

\begin{proof}[Proof of Claim~\ref{clm-3.6}]
Suppose that \(\ell\) is even. Both centers of \(\ds\) have
odd degree \(\ell+1\). If \(a\in U\cap W\),
attaching \(z\) and \(w\) to \(a\) as leaves would raise its degree
from \(1\) to \(3\) and yield an OST of \(G\).
Hence \(U\cap W=\varnothing\). Since
\(\min\set{\card U,\card W}\ge\ell\), we have
\[
   2\ell\le\card U+\card W=\card{U\cup W}\le\card D=2\ell,
\]
which implies \(\card U=\card W=\ell\) and \(U\cup W=D\).
As \(\N(z)\subseteq U\cup\set w\) and
\(\dt_G(z)\ge d=\ell+1>\card U\), we have \(zw\in E(G)\).
Every \(u\in D\) now satisfies \(\dt_C(u)=1\), so
\(\dt_D(u)\ge\ell-\dt_C(u)=\ell-1\) by~\eqref{e-4}.

We first treat \(\ell=2\). Write \(A=\set{a,a'}\) and
\(B=\set{b,b'}\). If \(U\) meets both sets, we may label the
vertices so that \(U=\set{a,b}\) and \(W=\set{a',b'}\).
If \(ab'\in E(G)\), then \(u=a\), \(p=b\) and \(q=b'\)
contradict Proposition~\ref{prop-3.1}, since \(b,b'\in B\).
Similarly, \(u=b\), \(p=a\) and \(q=a'\) exclude \(a'b\).
Thus \(G[D]\) is a subgraph of the cycle \(aa'b'ba\) with
minimum degree at least one. It contains a perfect matching,
since deleting two adjacent edges of the cycle would isolate
a vertex.

If \(aa',bb'\in E(G)\), take the path \(azb\) and attach \(x,a'\)
to \(a\), \(w\) to \(z\) and \(y,b'\) to \(b\).
If \(ab,a'b'\in E(G)\), take the path \(axa'\) and attach \(b,z\)
to \(a\), \(y\) to \(x\) and \(b',w\) to \(a'\).
Each construction yields an OST with three vertices of degree
three and five leaves. This contradiction shows that we may
assume \(U=A\) and \(W=B\).

If either side contains an edge, say \(aa'\), then no edge
joins \(A\) to \(B\). Indeed, given such an edge, say \(ab\),
take the path \(aby\) and attach \(a',z\) to \(a\), \(w\) to \(b\)
and \(b',x\) to \(y\). This again yields an OST. Hence
\(\ed(A,B)=0\), and \(\dt_D(b)\ge1\) implies \(bb'\in E(G)\).
Now \(A\cup\set{x,z}\) and \(B\cup\set{y,w}\) each induce
a copy of \(K_4\) with one edge deleted. The only edges between
the copies are \(xy\) and \(zw\), so \(G\cong G'\), contrary to
the hypothesis. Thus both sides are independent when \(\ell=2\).

It remains to consider even \(\ell\ge4\).
Suppose that \(U\) meets both sides. By symmetry, we may assume
that \(\card{U\cap A}\ge\card{U\cap B}\). Then
\(\card{U\cap A}\ge\frac{\card U}{2}=\frac{\ell}{2}\ge2\).
Choose \(u\in U\cap A\). Thus \(U\sm\set u\) still meets
both sides. Since \(\dt_A(u)+\dt_B(u)=\dt_D(u)\ge3\),
some \(L\in\set{A,B}\) satisfies \(\dt_L(u)\ge2\).
Choose \(p\in (U\sm\set u)\cap L\) and
\(q\in\N_L(u)\sm\set p\). By Proposition~\ref{prop-3.1},
\(p\) and \(q\) lie on opposite sides, contrary to \(p,q\in L\).
Hence \(U\) lies in one side. Since \(\card U=\card A=\card B\)
and \(W=D\sm U\), we have \(\set{U,W}=\set{A,B}\).
If \(uq\in E(G[L])\) for some \(L\in\set{A,B}\), then
\(\card{L\sm\set{u,q}}=\ell-2\ge2\). Choose
\(p\in L\sm\set{u,q}\). Since \(L\in\set{U,W}\),
Proposition~\ref{prop-3.1} again requires \(p\) and \(q\) to lie
on opposite sides, a contradiction. Thus both sides are independent.
\end{proof}

For even \(\ell\), we may label \(z\) and \(w\) so that
\(U=A\) and \(W=B\) by Claim~\ref{clm-3.6}. Then \(A\cup\set{y,w}\) and
\(B\cup\set{x,z}\) form a bipartition of \(G\) with both parts
of size \(\ell+2\equiv0\pmod2\). Figure~\ref{fig-3.5} shows
\(xy\) and \(zw\) in red and omits the edges between \(A\) and \(B\).

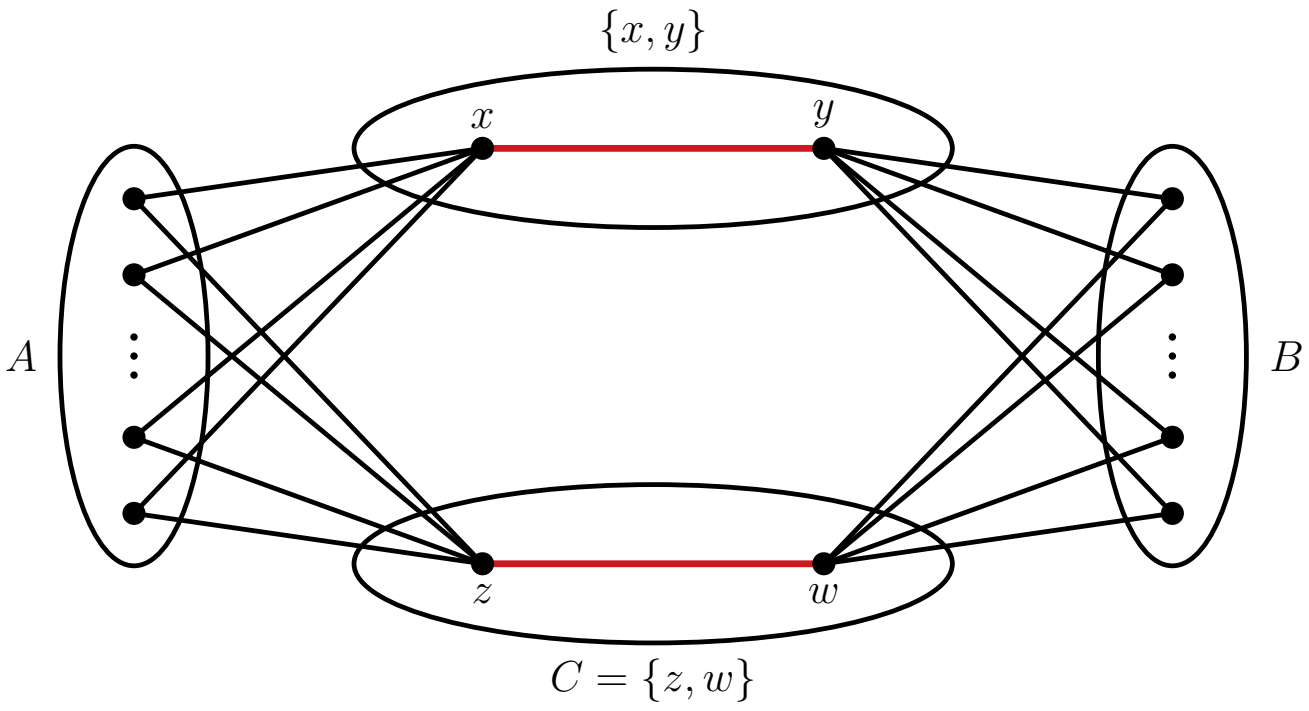
\begin{figure}[!htbp]
\centering
\begin{tikzpicture}[illustration]
  \draw[region] (-5.05,0) ellipse [x radius=.72,y radius=2.04];
  \draw[region] ( 5.05,0) ellipse [x radius=.72,y radius=2.04];
  \draw[region] (0,2.02) ellipse [x radius=2.91,y radius=.77];
  \draw[region] (0,-2.02) ellipse [x radius=2.91,y radius=.77];
  \coordinate (x) at (-1.66,2.02);
  \coordinate (y) at ( 1.66,2.02);
  \coordinate (z) at (-1.66,-2.02);
  \coordinate (w) at ( 1.66,-2.02);
  \node[left=5pt] at (-5.77,0) {\(A\)};
  \node[right=5pt] at (5.77,0) {\(B\)};
  \node[above=3pt] at (0,2.79) {\(\{x,y\}\)};
  \node[below=3pt] at (0,-2.79) {\(C=\{z,w\}\)};
  \foreach \abscissa/\upper/\lower in {-5.05/x/z,5.05/y/w}{
    \foreach \height in {1.53,.79,-.79,-1.53}{
      \draw[treeedge] (\upper)--(\abscissa,\height)--(\lower);
      \node[point] at (\abscissa,\height) {};
    }
    \vcontinuation{\abscissa}{0}
  }
  \draw[highlight] (x)--(y) (z)--(w);
  \namedpoint{x}{above}{x} \namedpoint{y}{above}{y}
  \namedpoint{z}{below}{z} \namedpoint{w}{below}{w}
\end{tikzpicture}
\caption{The bipartition of \(G\) for even \(\ell\).}
\label{fig-3.5}
\end{figure}

\Needspace{10\baselineskip}
To exclude odd \(\ell\), we need a claim that applies to every
choice of the central edge.

\begin{claim}\label{clm-3.7}
Suppose that \(\ell\) is odd and let \(xy\) be any edge of
\(G\) with \(\N(x)\cap\N(y)=\varnothing\).
If \(V(G)\sm V(\ds)=\set{z,w}\), then
\begin{equation}\label{e-5}
   zw\notin E(G).
\end{equation}
\end{claim}

\begin{proof}[Proof of Claim~\ref{clm-3.7}]
Fix such an edge \(xy\) and define \(A,B,D,U,W\) relative
to \(xy\). Since \(\card A+\card B=n-4=2\ell\) and
\(\min\set{\card A,\card B}\ge d-1=\ell\), both sides
have size \(\ell\).

Suppose that \(zw\in E(G)\). Let \(S\in\set{U,W}\).
For each \(u\in S\), we have \(\dt_D(u)\ge\ell-2\ge1\)
by~\eqref{e-4}.
For each \(q\in\N_D(u)\), every \(p\in S\sm\set{u,q}\)
lies on the same side as \(q\) by Proposition~\ref{prop-3.1}.
Thus \(S\sm\set u\) lies on the side containing \(q\).
Since \(S\sm\set u\ne\varnothing\), all vertices of
\((S\sm\set u)\cup\N_D(u)\) lie on one side.

Since \(\card S\ge\ell\ge3\), some \(L\in\set{A,B}\) satisfies
\(\card{S\cap L}\ge2\). Choose \(u\in S\cap L\).
As \(\card{(S\sm\set u)\cap L}=\card{S\cap L}-1\ge1\),
the side containing \(S\sm\set u\) is \(L\). Thus \(S\subseteq L\),
and \(\ell\le\card S\le\card L=\ell\) implies \(S=L\).
In particular, \(U,W\in\set{A,B}\). Taking \(S=U\) in the
preceding argument, we have \(\N_D(u)\subseteq U\) for every
\(u\in U\). Hence \(\ed(A,B)=0\).

If \(U=W\), then every \(a\in D\sm U\) satisfies
\(\dt_C(a)=0\) and \(\N_D(a)\subseteq(D\sm U)\sm\set a\).
Consequently,
\[
   d\le\dt_G(a)=1+\dt_D(a)+\dt_C(a)
   \le1+(\card{D\sm U}-1)=\ell=d-1,
\]
a contradiction. Thus \(U\ne W\), and we may assume that
\(U=A\) and \(W=B\).

Choose \(u\in U\) and \(v\in W\). By~\eqref{e-4} and
\(\ed(A,B)=0\),
\[
   \min\set{\dt_A(u),\dt_B(v)}
   =\min\set{\dt_D(u),\dt_D(v)}\ge\ell-2\ge1.
\]
Choose \(q\in\N_A(u)\) and \(p\in\N_B(v)\).
Since \(p\) and \(q\) lie on opposite sides,
Proposition~\ref{prop-3.2} implies \((q,p)=(v,u)\).
This is impossible since \(q\in A\) and \(v\in B\).
\end{proof}

Assume from now on that \(\ell\) is odd.
By~\eqref{e-5}, \(U=\N(z)\) and \(W=\N(w)\). Hence
\(\min\set{\card U,\card W}\ge d=\ell+1\). As \(U\cup W\subseteq D\),
\[
   \card{U\cap W}=\card U+\card W-\card{U\cup W}
   \ge2(\ell+1)-2\ell=2.
\]

\Needspace{9\baselineskip}
\begin{claim}\label{clm-3.8}
For every \(t\in D\), we have \(\dt_A(t)\dt_B(t)=0\).
\end{claim}

\begin{proof}[Proof of Claim~\ref{clm-3.8}]
Suppose that \(t\in D\) has neighbors \(a\in A\) and \(b\in B\).
Reattach the leaves \(a\) and \(b\) to \(t\) by replacing
\(xa\) and \(yb\) in \(\ds\) with \(ta\) and \(tb\), respectively.
The resulting tree \(T'\) on \(V(G)\sm\set{z,w}\) satisfies
\(\dt_{T'}(x)=\dt_{T'}(y)=1+\ell-1=\ell\) and
\(\dt_{T'}(t)=3\). Since \(\ell\) is odd and all other
vertices are leaves, \(T'\) is odd.

Since \(\card{U\cap W}\ge2\), choose \(h\in(U\cap W)\sm\set t\).
Every vertex of \(D\sm\set t\), including \(a\) and \(b\),
is a leaf of \(T'\). Attaching \(z\) and \(w\) to \(h\) as leaves
raises its degree from \(1\) to \(3\) and preserves all other
degrees of \(T'\). The resulting spanning tree is odd,
a contradiction.
\end{proof}

\Needspace{9\baselineskip}
For \(L\in\set{A,B}\), let \(I_L=\set{u\in L:\dt_L(u)>0}\).

\begin{claim}\label{clm-3.9}
Each nonempty set \(I_L\) has at least \(\ell-1\) vertices,
and \(I_A\cup I_B\subseteq U\cup W\).
\end{claim}

\begin{proof}[Proof of Claim~\ref{clm-3.9}]
Let \(u\in I_L\). Since \(\dt_L(u)>0\), Claim~\ref{clm-3.8}
implies \(\N_D(u)=\N_L(u)\). Each neighbor of \(u\) in \(L\)
also belongs to \(I_L\). Thus \(\set u\cup\N_D(u)\subseteq I_L\).
By~\eqref{e-4}, \(\card{I_L}\ge1+\dt_D(u)\ge1+(\ell-2)=\ell-1\).
On the other hand, \(\dt_D(u)=\dt_L(u)\le\card L-1=\ell-1\).
Hence
\[
   \dt_C(u)=\dt_G(u)-1-\dt_D(u)
   \ge d-1-(\ell-1)=d-\ell=1.
\]
Thus \(u\) is adjacent to \(z\) or \(w\), so \(u\in U\cup W\).
\end{proof}

We now distinguish three cases according to which of \(I_A\)
and \(I_B\) are empty.

\begin{case}\label{case-3.6}
\(I_A\ne\varnothing\) and \(I_B\ne\varnothing\).

Since \(I_A\cap I_B=\varnothing\), Claim~\ref{clm-3.9} implies
\[
   \card{D\sm(I_A\cup I_B)}
   =\card D-\card{I_A}-\card{I_B}
   \le2\ell-2(\ell-1)=2.
\]
As \(\min\set{\card U,\card W}\ge\ell+1\ge4\), both \(U\)
and \(W\) meet \(I_A\cup I_B\).

We can choose \(u\in U\) and \(v\in W\) with one in \(I_A\)
and the other in \(I_B\). Indeed, if \(U\) meets only one
of these sets, then \(W\) contains the other by
Claim~\ref{clm-3.9}. If \(U\) meets both, first choose
\(v\in W\cap(I_A\cup I_B)\) and then choose \(u\in U\)
in the set that does not contain \(v\).
By symmetry, assume that \(u\in I_A\) and \(v\in I_B\).
Choose \(q\in\N_A(u)\) and \(p\in\N_B(v)\).
Since \(p\) and \(q\) lie on opposite sides,
Proposition~\ref{prop-3.2} implies \((q,p)=(v,u)\),
contrary to \(q\in A\) and \(v\in B\).
\end{case}

\begin{case}\label{case-3.7}
Exactly one of \(I_A\) and \(I_B\) is nonempty.

By symmetry, assume that \(I_A\ne\varnothing\) and
\(I_B=\varnothing\). Then \(B\) is independent, and no vertex
of \(I_A\) has a neighbor in \(B\) by Claim~\ref{clm-3.8}.
Thus \(\N_D(b)=\N_A(b)\subseteq A\sm I_A\) for every \(b\in B\).
By~\eqref{e-4} and Claim~\ref{clm-3.9},
\[
   1\le\ell-2\le\dt_D(b)=\dt_A(b)
   \le\card{A\sm I_A}=\ell-\card{I_A}\le\ell-(\ell-1)=1.
\]
Equality holds throughout. Thus \(\ell-2=1\), so \(\ell=3\)
and \(d=\ell+1=4\). Also, \(\card{A\sm I_A}=1\) and
\(\card{I_A}=\ell-1=2\). Write \(A\sm I_A=\set a\) and
\(I_A=\set{h,h'}\). Since
\(\varnothing\ne\N_A(h)\subseteq I_A\sm\set h=\set{h'}\),
we have \(hh'\in E(G)\).

Fix \(b\in B\). As \(\N(b)\subseteq\set{y,a,z,w}\) and
\(\dt_G(b)\ge4\), we have \(\N(b)=\set{y,a,z,w}\).
Since \(\N(y)=\set x\cup B\), we have
\(\N(y)\cap\N(b)=\varnothing\).
The double star \(T_{yb}\) has sides
\(\N(y)\sm\set b=\set x\cup(B\sm\set b)\) and
\(\N(b)\sm\set y=\set{a,z,w}\), each of size \(3\).
Its uncovered set is
\(V(G)\sm V(T_{yb})=A\sm\set a=\set{h,h'}\).
Since \(\ell=3\) is odd, \(yb\) satisfies the hypotheses of
Claim~\ref{clm-3.7}. Thus~\eqref{e-5} applied to \(yb\)
implies \(hh'\notin E(G)\), a contradiction.
\end{case}

\begin{case}\label{case-3.8}
\(I_A=I_B=\varnothing\).

Both \(A\) and \(B\) are independent. Let \((L,R)\) be either
\((A,B)\) or \((B,A)\). For each \(S\in\set{U,W}\),
\[
   \card{S\cap L}=\card S-\card{S\sm L}
   \ge\card S-\card R\ge(\ell+1)-\ell=1.
\]
Thus \(U\) and \(W\) each meet both sides.

Let \(u\in U\cap L\) and \(v\in W\cap R\) be arbitrary.
By~\eqref{e-4}, \(\min\set{\dt_D(u),\dt_D(v)}\ge\ell-2\ge1\).
Since \(\N_D(u)\subseteq R\) and \(\N_D(v)\subseteq L\),
any \(q\in\N_D(u)\) and \(p\in\N_D(v)\) lie on opposite
sides. By Proposition~\ref{prop-3.2}, we have
\((q,p)=(v,u)\) for every such pair. Hence
\(\N_D(u)=\set v\) and \(\N_D(v)=\set u\).
For fixed \(v\in W\cap R\), the equality \(\N_D(v)=\set u\)
holds for every \(u\in U\cap L\). Thus \(\card{U\cap L}=1\).
   Taking \(L=A\) and \(L=B\) in turn, we obtain
\[
   4\le\ell+1\le\card U
   =\card{U\cap A}+\card{U\cap B}=1+1=2,
\]
a contradiction.
\end{case}

All three cases lead to a contradiction. Hence \(\ell\) is even,
and the bipartition obtained from Claim~\ref{clm-3.6} has two
parts of even size \(\ell+2\). This completes the proof.
\end{proof}

\subsection{The exceptional graphs}\label{subsec-3.3}

\begin{proof}[Proof of Theorem~\ref{thm-2.2} and Remark~\ref{rem-2.3}]
We first prove that \(G'\) has no OST. Suppose, to the contrary,
that \(T\) is an OST of \(G'\). Since \(G'\) is cubic, we have
\(\dt_T(v)\in\set{1,3}\) for every \(v\in V(G')\).
Let \(t=\card{\set{v\in V(G'):\dt_T(v)=3}}\). Then
\[
   3t+(8-t)=\sum_{v\in V(G')}\dt_T(v)
   =2\card{E(T)}=2(8-1)=14,
\]
so \(t=3\). Thus \(T\) has \(5\) leaves. Since
\(\dt_{G'-E(T)}(v)=3-\dt_T(v)\), the graph \(G'-E(T)\)
has five vertices of degree two and three isolated vertices.
Every nontrivial component of \(G'-E(T)\) is a cycle of
length at least three. Since \(5<2\cdot3\), there is exactly
one such component, so \(G'-E(T)\cong C_5\cup3K_1\).

Let \(C\) be the cycle of length five in \(G'-E(T)\).
Each of the two copies of \(K_4\) with one edge deleted has
only four vertices, so \(C\) meets both copies. A cycle crosses
a cut an even number of times. Thus \(C\) contains both edges
of the cut, \(a_1a_2\) and \(b_1b_2\). Deleting these two
edges from \(C\) leaves a path \(P_i\) joining \(a_i\) and
\(b_i\) in each copy \(i=1,2\). Since \(a_ib_i\notin E(G')\),
we have \(\card{E(P_i)}\ge2\) for \(i=1,2\). Consequently,
\[
   5=\card{E(C)}
   =2+\card{E(P_1)}+\card{E(P_2)}
   \ge 6,
\]
a contradiction.

We next verify the exceptions in \(\mathcal F_n\).

\begin{claim}\label{clm-3.10}
Every \(G\in\mathcal F_n\) satisfies
\(\delta(G)\ge\frac{n}{2}-1\).
The only disconnected member of \(\mathcal F_n\) is
\(2K_{\frac{n}{2}}\).
\end{claim}

\begin{proof}[Proof of Claim~\ref{clm-3.10}]
Every vertex of \(2K_{\frac{n}{2}}\) has degree
\(\frac{n}{2}-1\). Adding a bridge between the two cliques
increases only the degrees of its endpoints, so
\(\delta(B_{\frac{n}{2}})=\frac{n}{2}-1\).
In \(K_{\frac{n}{2}-1,\frac{n}{2}+1}\), the vertices in the
larger and smaller parts have degrees \(\frac{n}{2}-1\) and
\(\frac{n}{2}+1\), respectively. Both \(B_{\frac{n}{2}}\) and
\(K_{\frac{n}{2}-1,\frac{n}{2}+1}\) are connected.

Let \(G=K_{\frac{n}{2},\frac{n}{2}}-M\), where
\(M\in\mathcal M\), and let \(L,R\) be its two parts.
Since each vertex is incident with at most one edge of \(M\),
we have \(\delta(G)\ge\frac{n}{2}-1\).
For distinct \(u,v\in L\), we have
\[
   \card{\N(u)\cap\N(v)}
   =\dt_G(u)+\dt_G(v)-\card{\N(u)\cup\N(v)}
   \ge2\left(\frac{n}{2}-1\right)-\frac{n}{2}
   =\frac{n}{2}-2>0.
\]
Thus all vertices of \(L\) lie in the same component of \(G\).
Every vertex of \(R\) has a neighbor in \(L\), so \(G\) is connected.
\end{proof}

\begin{claim}\label{clm-3.11}
For every connected \(G\in\mathcal F_n\), there is a set
\(L\subseteq V(G)\) of even cardinality such that every spanning
tree \(T\) of \(G\) satisfies \(\sum_{u\in L}\dt_T(u)=n-1\).
\end{claim}

\begin{proof}[Proof of Claim~\ref{clm-3.11}]
If \(G\cong B_{\frac{n}{2}}\), then \(4\mid n\).
Let \(L\) be the vertex set of either clique.
Thus \(\card L=\frac{n}{2}\) is even. Every spanning tree \(T\)
of \(G\) contains the unique bridge of \(G\). Deleting this
bridge from \(T\) leaves a tree on each clique. Hence
\[
   \sum_{u\in L}\dt_T(u)
   =2\card{E(T[L])}+1
   =2\left(\frac{n}{2}-1\right)+1=n-1.
\]

Otherwise, \(G\) is bipartite. Let \(L\) be either part.
Then \(\card L=\frac{n}{2}\) if \(4\mid n\) and
\(\card L=\frac{n}{2}\pm1\) if \(n\equiv2\pmod4\).
In either case, \(\card L\) is even. Every edge of a spanning
tree \(T\) has exactly one endpoint in \(L\), so
\(\sum_{u\in L}\dt_T(u)=\card{E(T)}=n-1\).
\end{proof}

The graph \(2K_{\frac{n}{2}}\) has no spanning tree. By
Claim~\ref{clm-3.10}, all other members of \(\mathcal F_n\) are
connected. If one of them had an OST \(T\), then
for the set \(L\) in Claim~\ref{clm-3.11} we would have
\[
   0\equiv\card L\equiv\sum_{u\in L}\dt_T(u)
   =n-1\equiv1\pmod2,
\]
a contradiction. Thus no member of \(\mathcal F_n\) has an OST.

For the converse, let \(G\) satisfy the degree bound and assume
\(G\not\cong G'\).

\begin{claim}\label{clm-3.12}
If \(G\) has no OST, then one of the following holds.
\begin{enumerate}
\item[\normalfont (i)] \(G\cong2K_{\frac{n}{2}}\).
\item[\normalfont (ii)] \(4\mid n\) and \(G\cong B_{\frac{n}{2}}\).
\item[\normalfont (iii)] \(G\) is bipartite with both parts of even cardinality.
\end{enumerate}
\end{claim}

\begin{proof}[Proof of Claim~\ref{clm-3.12}]
Assume that \(G\) has no OST.
Suppose first that \(G\) has \(k\ge2\) components of orders
\(s_1,\ldots,s_k\). Since \(s_i\ge\delta(G)+1\ge\frac{n}{2}\)
for every \(1\le i\le k\), we have
\[
   n=\sum_{i=1}^{k}s_i
   \ge k(\delta(G)+1)\ge\frac{kn}{2}\ge n,
\]
which implies that \(k=2\) and
\(s_1=s_2=\frac{n}{2}\). Every vertex has at least
\(\frac{n}{2}-1\) neighbors in its own component.
Thus both components are complete, and (i) holds.

Suppose now that \(G\) is connected. By Lemma~\ref{lem-3.1},
there exists an edge \(xy\in E(G)\) with
\(\N(x)\cap\N(y)=\varnothing\). For the double star \(\ds\)
of Section~\ref{subsec-3.1}, the set \(C\) of uncovered
vertices satisfies
\[
   \card C=n-\dt_G(x)-\dt_G(y)
   \le n-2\delta(G)
   \le n-2\left(\frac{n}{2}-1\right)=2.
\]
If \(\card C\le1\), Lemma~\ref{lem-3.2} yields (ii) or (iii).
If \(\card C=2\), Lemma~\ref{lem-3.3} yields (iii).
\end{proof}

Suppose to the contrary that \(G\) has no OST and is not
isomorphic to any member of \(\mathcal F_n\). This excludes
(i) and (ii) of Claim~\ref{clm-3.12}, so \(G\) is bipartite
with both parts of even cardinality. 
Let \(L,R\) be the two parts of \(G\) with \(\card L\le\card R\).
For every \(v\in R\),
\[
   \frac{n}{2}-1\le\delta(G)\le\dt_G(v)\le\card L\le\frac{n}{2}.
\]
Hence \(\card L\in\set{\frac{n}{2}-1,\frac{n}{2}}\).
Since \(\card L\) is even, we distinguish two cases according
to the parity of \(\frac{n}{2}\).

\begin{case}\label{case-3.9}
\(n\equiv2\pmod4\).

Since \(\frac{n}{2}\) is odd, we have
\(\card L=\frac{n}{2}-1\) and
\(\card R=n-\card L=\frac{n}{2}+1\).
For each \(v\in R\), the inequalities
\(\card L=\frac{n}{2}-1\le\dt_G(v)\le\card L\)
imply \(\dt_G(v)=\card L\). Hence
\[
   \ed(L,R)=\sum_{v\in R}\dt_G(v)=\card L\card R.
\]
Therefore \(G\cong K_{\frac{n}{2}-1,\frac{n}{2}+1}\).
\end{case}

\begin{case}\label{case-3.10}
\(n\equiv0\pmod4\).

Since \(\frac{n}{2}\) is even, we have
\(\card L=\card R=\frac{n}{2}\).
Let \(M=\set{uv:u\in L,\,v\in R,\,uv\notin E(G)}\).
For each \(u\in L\),
\[
   \card{R\sm\N(u)}=\card R-\dt_G(u)
   \le\frac{n}{2}-\left(\frac{n}{2}-1\right)=1.
\]
Similarly, \(\card{L\sm\N(v)}\le1\) for every \(v\in R\).
Thus no two edges of \(M\) share an endpoint, so \(M\) is
a matching, possibly empty. Hence \(M\in\mathcal M\) and
\(G\cong K_{\frac{n}{2},\frac{n}{2}}-M\).
\end{case}

In both cases \(G\) is isomorphic to a member of \(\mathcal F_n\),
contrary to our assumption. Hence \(G\) has an OST. This proves
Theorem~\ref{thm-2.2} for \(n\ge10\) and Remark~\ref{rem-2.3}
for \(n=8\).
\end{proof}

\Needspace{16\baselineskip}
\section{Proofs for prescribed edges}\label{sec-4}

\subsection{The minimum degree threshold}\label{subsec-4.1}

\begin{proof}[Proof of Theorem~\ref{thm-2.4}]
We first show that in either case, no OST of \(G\) contains
\(xy\). Suppose, to the contrary, that \(T\) is an OST of
\(G\) containing \(xy\).

In case~(i), let \(A\) be either part of \(G\). Since
\(4\mid n\) and every edge of \(T\) has exactly one endpoint
in \(A\), we have
\[
   0\equiv\frac{n}{2}=\card A
   \equiv\sum_{v\in A}\dt_T(v)
   =\card{E(T)}=n-1\equiv1\pmod2,
\]
a contradiction.

In case~(ii), let \(A,B\) be the two parts of \(G-\set{xy}\),
where \(x,y\in A\). Since \(n\equiv2\pmod4\) and every edge
of \(T\) except \(xy\) has exactly one endpoint in \(B\),
we have
\[
   1\equiv\frac{n}{2}=\card B
   \equiv\sum_{v\in B}\dt_T(v)
   =\card{E(T)}-1=n-2\equiv0\pmod2,
\]
again a contradiction.

Conversely, suppose that no OST of \(G\) contains \(xy\).
Since \(xy\) itself is an odd tree, we may choose an odd
subtree \(T\) of \(G\) of maximum order subject to
\(xy\in E(T)\). Let \(S=V(T)\), \(R=V(G)\sm S\) and
\(r=\card R\). As \(T\) is not spanning and both \(n\)
and \(\card S\) are even, we have \(r=n-\card S>0\) and
\(r\equiv0\pmod2\). Hence \(r\ge2\).

\begin{claim}\label{clm-4.1}
For every such \(T\), we have \(R=\set{a,b}\) for some edge
\(ab\in E(G)\) with \(\dt_G(a)=\dt_G(b)=\frac{n}{2}\) and
\mbox{\(\N(b)=V(G)\sm\N(a)\)}.
\end{claim}

\begin{proof}[Proof of Claim~\ref{clm-4.1}]
For every \(u\in S\), we have \(\dt_R(u)\le1\), since otherwise
we could attach two neighbors of \(u\) in \(R\) as leaves
and retain \(xy\). Thus
\(\frac{n}{2}\le\dt_G(u)\le\card S-1+1=n-r\). For \(v\in R\),
\(\dt_S(v)=\dt_G(v)-\dt_R(v)\ge\frac{n}{2}-r+1\). Hence
\[
   r\left(\frac{n}{2}-r+1\right)
   \le\sum_{v\in R}\dt_S(v)=\ed(S,R)
   =\sum_{u\in S}\dt_R(u)\le n-r.
\]
As \(2\le r\le\frac{n}{2}\), we have
\[
   0\le(r-2)\left(\frac{n}{2}-r\right)
   =r\left(\frac{n}{2}-r+1\right)-(n-r)\le0.
\]
Thus \(r\in\set{2,\frac{n}{2}}\). Equality throughout the edge
count implies \(\dt_R(u)=1\) for all \(u\in S\) and
\(\dt_S(v)=\frac{n}{2}-r+1\) for all \(v\in R\).

Suppose that \(r=\frac{n}{2}>2\). Then \(r\) is even and
\(r\ge4\). For every \(u\in S\),
\(r-1\le\dt_G(u)-1=\dt_S(u)\le\card S-1=r-1\).
Thus \(G[S]\cong K_r\). Since \(\dt_R(u)=\dt_S(v)=1\) for
\(u\in S\) and \(v\in R\), the edges between \(S\) and \(R\)
form a perfect matching. Let \(\N_R(x)=\set{x'}\) and
\(\N_R(y)=\set{y'}\). Choose \(p\in S\sm\set{x,y}\) and
form the double star \(T'\) with
\[
   E(T')=\set{xy,xp,xx',yy'}\cup\set{yu:u\in S\sm\set{x,y,p}}.
\]
We have \(\dt_{T'}(x)=3\) and
\(\dt_{T'}(y)=1+(r-3)+1=r-1\). All other vertices are leaves.
Thus \(T'\) is odd, \(xy\in E(T')\) and
\(\card{V(T')}=\card S+2\), contrary to the choice of \(T\).

Hence \(r=2\). Write \(R=\set{a,b}\). For \(v\in R\),
\[
   1\ge\dt_R(v)=\dt_G(v)-\dt_S(v)
   \ge\frac{n}{2}-\left(\frac{n}{2}-1\right)=1.
\]
Thus \(ab\in E(G)\) and \(\dt_G(a)=\dt_G(b)=\frac{n}{2}\).
Since \(\dt_R(u)=1\) for all \(u\in S\), we have
\(\N(a)\cap\N(b)=\varnothing\), so \(\N(b)=V(G)\sm\N(a)\).
\end{proof}

Let \(L=\N(a)\) and \(P=\N(b)\). Root the components of
\(T-\set{xy}\) at \(x\) and \(y\), respectively. For each
\(v\in S\), let \(C_T(v)\) be the set of its children.
Then \(\card{C_T(v)}=\dt_T(v)-1\equiv0\pmod2\), including
at \(x\) and \(y\).

\begin{claim}\label{clm-4.2}
For every \(v\in S\sm\set{x,y}\),
\[
   \N(v)=
   \begin{cases}
      P, & v\in L,\\
      L, & v\in P.
   \end{cases}
\]
\end{claim}

\begin{proof}[Proof of Claim~\ref{clm-4.2}]
First let \(v\in S\sm\set{x,y}\) be a leaf of \(T\) with
parent \(h\). Write
\(R=\set{s,t}\) with \(\N_R(h)=\set s\). Replacing \(v\)
by \(s\) at \(h\) yields an odd tree \(T'\) with
\(E(T')=(E(T)\sm\set{hv})\cup\set{hs}\).
Since \(xy\in E(T')\), \(\card{V(T')}=\card S\) and
\(V(G)\sm V(T')=\set{v,t}\), Claim~\ref{clm-4.1} implies
\(vt\in E(G)\) and
\[
   \N(v)=V(G)\sm\N(t)=\N(s).
\]
Thus \(v\in\N(t)\) and \(h\in\N(s)\) lie in opposite parts.
The argument applies to every leaf outside \(\set{x,y}\) of
any odd tree on \(S\) containing \(xy\), since every such tree
has maximum order and leaves the same two vertices uncovered.

If the claim fails, choose a vertex \(v\) violating it at maximum
distance from its root. By symmetry, let \(v\in L\).
Then \(\card{C_T(v)}\ge2\). Each \(u\in C_T(v)\) satisfies
the claim. Since \(v\in\N(u)\cap L\), we have \(u\in P\)
and \(\N(u)=L\).

Let \(h\) be the parent of \(v\). Since \(v\in C_T(h)\) and
\(\card{C_T(h)}\equiv0\pmod2\), choose \(v'\in C_T(h)\sm\set v\).
Let \(p\) be a leaf in the subtree rooted at \(v'\) and let
\(q\) be its parent. Both lie outside the subtree rooted at \(v\).
By the leaf case, \(\card{\set{p,q}\cap L}=1\). Let \(w\) be
the unique vertex in this intersection. Then
\(w\in L=\N(u)\) for every \(u\in C_T(v)\). Define \(T'\) by
\[
   E(T')=\bigl(E(T)\sm\set{vu:u\in C_T(v)}\bigr)
         \cup\set{wu:u\in C_T(v)}.
\]
Each detached subtree rejoins the remaining tree at \(w\).
Hence \(T'\) is a tree on \(S\) containing \(xy\). Only the
degrees of \(v\) and \(w\) change, with \(\dt_{T'}(v)=1\) and
\(\dt_{T'}(w)=\dt_T(w)+\card{C_T(v)}\equiv1\pmod2\).
Thus \(T'\) is odd and \(v\) is a leaf of \(T'\). Since
\(V(T')=S\) and \(v\in L\), the leaf case applied to \(T'\)
yields \(\N(v)=P\), contrary to the choice of \(v\).
\end{proof}

By Claim~\ref{clm-4.2} and the definitions of \(L\) and \(P\),
every pair of distinct vertices other than the pair \(x,y\) is
adjacent if and only if its vertices lie in opposite parts.
We distinguish two cases.

\begin{case}\label{case-4.1}
The vertices \(x\) and \(y\) lie in opposite parts.

Since \(xy\in E(G)\), we have \(G\cong K_{\frac{n}{2},\frac{n}{2}}\).
Every edge of \(T\) meets \(S\cap L\) exactly once. As \(T\) is odd,
\[
 \frac{n}{2}-1=\card{S\cap L}
 \equiv\sum_{v\in S\cap L}\dt_T(v)=n-3\equiv1\pmod2.
\]
Thus \(4\mid n\), proving (i).
\end{case}

\begin{case}\label{case-4.2}
The vertices \(x\) and \(y\) lie in the same part, say \(P\).

Here \(G-\set{xy}\cong K_{\frac{n}{2},\frac{n}{2}}\).
Every edge of \(T\) except \(xy\) meets \(S\cap L\) exactly once.
Hence
\[
 \frac{n}{2}-1=\card{S\cap L}
 \equiv\sum_{v\in S\cap L}\dt_T(v)=n-4\equiv0\pmod2.
\]
Thus \(n\equiv2\pmod4\), proving (ii).
\end{case}

These cases exhaust the possible positions of \(x\) and \(y\).
\end{proof}

\subsection{Orderings and matchings}\label{subsec-4.2}
Let \(G\) be a connected graph and fix \(xy\in E(G)\).
In a spanning tree rooted at the edge \(xy\), each vertex has
degree one plus its number of children. The tree is therefore
odd if and only if the children of each vertex can be paired.
For a connected ordering \(\pi\in\ord_{xy}\), two vertices
\(v_i,v_j\) with \(3\le i<j\le n\) can share an earlier parent
precisely when \(A_i\cap A_j\ne\varnothing\).

\begin{proof}[Proof of Theorem~\ref{thm-2.6}]
Since \(G\) is connected, we may extend \((x,y)\) to a connected
ordering of \(V(G)\) by successively choosing a vertex adjacent
to some earlier vertex. Thus \(\ord_{xy}\ne\varnothing\).

Fix \(\pi=(v_1,\ldots,v_n)\in\ord_{xy}\). For each \(3\le i\le n\),
choose a parent \(p_i\in A_i\). Let \(T\) be the spanning subgraph
of \(G\) with
\[
   E(T)=\set{xy}\cup\set{v_ip_i:3\le i\le n}.
\]
Since \(p_i\in\set{v_1,\ldots,v_{i-1}}\), each \(v_i\) joins the
preceding tree by exactly one edge. Thus \(T\) is a spanning tree
of \(G\) containing \(xy\). We say that \(T\) is \emph{compatible}
with \(\pi\) and denote by \(\oddT_\pi\) the family of all spanning
trees compatible with \(\pi\).

For \(v\in V(G)\), let \(c_T(v)\) be the number of children
of \(v\) in \(T\).
Since \(xy\) contributes one to the degree of each of \(x\) and
\(y\), and every other vertex has exactly one parent, we have
\(\dt_T(v)=1+c_T(v)\) for every \(v\in V(G)\).
Let \(\ep(T)\) denote the number of vertices of even degree in
\(T\), and let \(\nu(F)\) denote the matching number of a graph
\(F\).

\begin{claim}\label{clm-4.3}
For every \(\pi\in\ord_{xy}\), we have
\[
   \min_{T\in\oddT_\pi}\ep(T)=n-2-2\nu(\HH).
\]
\end{claim}

\begin{proof}[Proof of Claim~\ref{clm-4.3}]
Let \(T\in\oddT_\pi\). For each \(v\in V(G)\), partition its
children into \(\left\lfloor\frac{c_T(v)}{2}\right\rfloor\)
pairs, leaving one child unpaired if \(c_T(v)\) is odd.
For every such pair \(v_i,v_j\), we have
\(p_i=p_j=v\in A_i\cap A_j\), and hence \(v_iv_j\in E(\HH)\).
Since every child has exactly one parent, these pairs form
a matching in \(\HH\). As \(\dt_T(v)=1+c_T(v)\), exactly
\(\ep(T)\) vertices have an odd number of children. There
are \(n-2\) children in all, so
\[
   2\nu(\HH)\ge
   \sum_{v\in V(G)}2\left\lfloor\frac{c_T(v)}{2}\right\rfloor
   =\sum_{v\in V(G)}c_T(v)-\ep(T)
   =n-2-\ep(T).
\]
Hence \(\ep(T)\ge n-2-2\nu(\HH)\).

To prove that equality is attainable, let \(M\) be a maximum
matching in \(\HH\) and let \(U\) be the set of vertices
unmatched by \(M\). Then
\(\card U=\card{V(\HH)}-2\card M=n-2-2\nu(\HH)\).
For each \(v_iv_j\in M\), choose \(p_i=p_j\in A_i\cap A_j\).
For \(v\in V(G)\), let \(m(v)\) be the number of edges of \(M\)
whose endpoints have \(v\) as their common parent. We distinguish
two cases.

\begin{case}\label{case-4.3}
\(U=\varnothing\).

In this case, \(M\) is a perfect matching in \(\HH\).
For every \(v\in V(G)\), the resulting tree \(T\) satisfies
\(\dt_T(v)=1+c_T(v)=1+2m(v)\equiv1\pmod2\).
Thus \(\ep(T)=0=n-2-2\nu(\HH)\).
\end{case}

\begin{case}\label{case-4.4}
\(U\ne\varnothing\).

For any two distinct vertices \(v_i,v_j\in U\), we have
\(A_i\cap A_j=\varnothing\). Otherwise, \(v_iv_j\in E(\HH)\),
and \(M\cup\set{v_iv_j}\) would be a matching of size
\(\card M+1\), contrary to the maximality of \(M\).

For each \(v_i\in U\), choose a parent \(p_i\in A_i\).
The unmatched vertices have distinct parents since their sets
of earlier neighbors are pairwise disjoint. Each matched pair
contributes two children to its parent. For every \(v\in V(G)\),
the resulting tree \(T\) satisfies
\[
   \dt_T(v)=1+c_T(v)=
   \begin{cases}
      2m(v)+2, & \text{if \(v\) has an unmatched child},\\[3pt]
      2m(v)+1, & \text{otherwise}.
   \end{cases}
\]
Precisely the parents of unmatched vertices have even degree
in \(T\), so
\(\ep(T)=\card U=n-2-2\nu(\HH)\).
\end{case}

In both cases, there exists \(T\in\oddT_\pi\) attaining the
lower bound. This proves the claim.
\end{proof}

It remains to show that every spanning tree of \(G\) containing
\(xy\) is compatible with some ordering in \(\ord_{xy}\).
Let \(T\) be such a tree and root the two components of
\(T-\set{xy}\) at \(x\) and \(y\), respectively. List \(x,y\)
first, followed by the remaining vertices in nondecreasing order
of their distances from their respective roots. Since every
parent precedes its children, the resulting ordering \(\pi\)
satisfies \(\pi\in\ord_{xy}\) and \(T\in\oddT_\pi\).

By Claim~\ref{clm-4.3} and the formula of Tutte and
Berge~\cite{Berge,Tutte}, we obtain
\[
   \begin{aligned}
   \ep(G,xy)
   &=\min_{\pi\in\ord_{xy}}\min_{T\in\oddT_\pi}\ep(T)\\
   &=\min_{\pi\in\ord_{xy}}\bigl(n-2-2\nu(\HH)\bigr)\\
   &=\min_{\pi\in\ord_{xy}}
     \max_{S\subseteq V(\HH)}
     \bigl(o(\HH-S)-\card S\bigr).
   \end{aligned}
\]
This completes the proof.
\end{proof}

\begin{proof}[Proof of Corollaries~\ref{cor-2.7} and~\ref{cor-2.8}]
For each \(\pi\in\ord_{xy}\), taking \(S=\varnothing\), we have
\[
   \max_{S\subseteq V(\HH)}
   \bigl(o(\HH-S)-\card S\bigr)\ge o(\HH)\ge0.
\]
Thus, by Theorem~\ref{thm-2.6}, \(\ep(G,xy)=0\) if and only if
there exists \(\pi\in\ord_{xy}\) such that
\(o(\HH-S)\le\card S\)
for every $S\subseteq V(\HH)$.
By Tutte's theorem~\cite{Tutte}, these inequalities hold if and
only if \(\HH\) has a perfect matching. For \(n=2\), \(\HH\)
has no vertices and the empty matching is perfect. This proves
Corollary~\ref{cor-2.7}.

Since \(n\ge2\), every spanning tree of \(G\) contains an edge.
Every connected ordering starts with two adjacent vertices.
Interchanging the first two vertices leaves \(A_i\) unchanged
for every \(i\ge3\) and thus preserves \(\HH\).
Hence, by Theorem~\ref{thm-2.6},
\[
   \min_{T\text{ a spanning tree of }G}\ep(T)
   =\min_{xy\in E(G)}\ep(G,xy)
   =\min_{\pi}\max_{S\subseteq V(\HH)}
    \bigl(o(\HH-S)-\card S\bigr),
\]
where \(\pi\) ranges over all connected orderings of \(V(G)\).
By the preceding argument, this minimum is zero if and only if
some such ordering satisfies \(o(\HH-S)\le\card S\) for every
\(S\subseteq V(\HH)\). This proves Corollary~\ref{cor-2.8}.
\end{proof}

\begin{proof}[Proof of Corollary~\ref{cor-2.10}]
Fix \(xy\in E(G)\). If \(n=2\), then \(G=K_2\),
\(\mathcal S_2=\set{\set{x,y}}\) and \(\ep(G,xy)=0\).
Thus both assertions hold. Assume that \(n\ge4\).

Suppose first that \(\set{x,y}\in\mathcal S_2\).
Set \(S_2=\set{x,y}\). For \(k=4,6,\ldots,n\), use the
definition of \(\mathcal S_{k-2}\) to choose
\(S_k\in\mathcal S_k\) and distinct vertices
\(u_k,v_k\in S_k\) such that \(S_{k-2}=S_k\sm\set{u_k,v_k}\)
and \(\N_{S_k}(u_k)\cap\N_{S_k}(v_k)\ne\varnothing\).
Choose \(w_k\) in this intersection. Since \(G\) has no loops,
\(w_k\notin\set{u_k,v_k}\), so \(w_k\in S_{k-2}\).
Finally, \(S_n=V(G)\) by the definition of \(\mathcal S_n\).

Let \(T_2\) be the tree consisting of the edge \(xy\).
For \(k=4,6,\ldots,n\), define \(T_k\) recursively by
\[
   E(T_k)=E(T_{k-2})\cup\set{u_kw_k,v_kw_k}.
\]
Since \(w_k\in S_{k-2}\), the graph \(T_k\) is a tree on
\(S_k\) obtained from \(T_{k-2}\) by attaching \(u_k\) and
\(v_k\) to \(w_k\) as leaves. Moreover,
\(\dt_{T_k}(w_k)=\dt_{T_{k-2}}(w_k)+2\), while the degrees
of all other vertices in \(S_{k-2}\) remain unchanged.
By induction, \(T_k\) is odd and \(xy\in E(T_k)\).
Thus \(T_n\) is an OST of \(G\) containing \(xy\), and hence
\(\ep(G,xy)=0\).

Conversely, suppose that \(\ep(G,xy)=0\). Let \(T_n\) be an
OST of \(G\) containing \(xy\) and let \(S_n=V(G)\).
We proceed by descending induction on \(k\). Suppose that
\(T_k\) is an odd tree on \(S_k\in\mathcal S_k\) containing
\(xy\), where \(k\ge4\). Root the two components of
\(T_k-\set{xy}\) at \(x\) and \(y\), respectively.
For each \(w\in S_k\), let \(C_{T_k}(w)\) denote the set
of children of \(w\). Then
\[
   \card{C_{T_k}(w)}=\dt_{T_k}(w)-1\equiv0\pmod2.
\]

Since \(\sum_{w\in S_k}\card{C_{T_k}(w)}=k-2>0\), we may
choose a vertex \(w\) of maximum depth among those with children.
By the choice of \(w\),
every vertex in \(C_{T_k}(w)\) is a leaf. Moreover,
\(\card{C_{T_k}(w)}\ge2\). Choose distinct vertices
\(u,v\in C_{T_k}(w)\) and let
\(S_{k-2}=S_k\sm\set{u,v}\). Since
\(w\in\N_{S_k}(u)\cap\N_{S_k}(v)\), the recursive definition
implies that \(S_{k-2}\in\mathcal S_{k-2}\).

Neither \(u\) nor \(v\) is a root, so deleting these two
leaves preserves \(xy\). Let \(T_{k-2}=T_k-\set{u,v}\). Since
\(\dt_{T_{k-2}}(w)=\dt_{T_k}(w)-2\equiv1\pmod2\),
the tree \(T_{k-2}\) is odd and still contains \(xy\).
Repeating this argument yields
\(S_2=\set{x,y}\in\mathcal S_2\).

Finally, every edge of \(G\) belongs to some OST if and only
if \(\ep(G,xy)=0\) for every \(xy\in E(G)\), which is
equivalent to \(E(G)\subseteq\mathcal S_2\).
\end{proof}

\subsection{An order for a biconnected chordal graph}\label{subsec-4.3}

We use chordality to choose a connected order in which the earlier
neighbors of every vertex after \(x,y\) form a clique. We then
choose parents and correct the degree parities by moving entire
branches. The tree remains compatible with the order after each
move. Pairing the children in the final tree will therefore produce
a perfect matching in the auxiliary graph.

\begin{proof}[Proof of Theorem~\ref{thm-2.11}]
Fix \(xy\in E(G)\) and let \(n=\card{V(G)}\). A vertex \(v\)
of a graph \(H\) is \emph{simplicial} if \(H[\N_H(v)]\) is
complete. We first recall the following result of
Dirac~\cite{Dirac} and include a proof for completeness.

\begin{claim}\label{clm-4.4}
Every connected chordal graph that is not complete has two
nonadjacent simplicial vertices.
\end{claim}

\begin{proof}[Proof of Claim~\ref{clm-4.4}]
We proceed by induction on the order of the graph. Every
connected graph of order at most two is complete. Let \(H\)
be a connected chordal graph of order at least three that is
not complete. Choose two nonadjacent vertices \(a,b\in V(H)\)
and a set \(S\subseteq V(H)\sm\set{a,b}\) minimal under
inclusion among the sets separating \(a\) and \(b\). Let
\(A\) and \(B\) be the vertex sets of the components of \(H-S\)
containing \(a\) and \(b\), respectively.

For each \(s\in S\), the minimality of \(S\) implies that
\(H-(S\sm\set s)\) contains a path from \(a\) to \(b\).
This path passes through \(s\), with its predecessor in \(A\)
and its successor in \(B\). Hence, for every $s\in S$,
\(\min\set{\card{\N_H(s)\cap A},\card{\N_H(s)\cap B}}\ge1\).

Suppose that \(s,t\in S\) are nonadjacent. For each
\(X\in\set{A,B}\), let \(P_X\) be a shortest path from \(s\)
to \(t\) in \(H[X\cup\set{s,t}]\). Such a path exists since
\(H[X]\) is connected and both \(s\) and \(t\) have neighbors
in \(X\). By the choice of \(P_X\), it is induced and
\(\card{E(P_X)}\ge2\). Since no edge joins \(A\) to \(B\),
the union \(P_A\cup P_B\) is an induced cycle of length
\[
   \card{E(P_A\cup P_B)}
   =\card{E(P_A)}+\card{E(P_B)}\ge4,
\]
contrary to the chordality of \(H\). Thus \(S\) is a clique.

For \(X\in\set{A,B}\), let \(H_X=H[X\cup S]\). Since every
vertex of \(S\) has a neighbor in \(X\), the graph \(H_X\)
is connected. Moreover, \(H_X\) is chordal and
\(\card{V(H_X)}=\card X+\card S<\card{V(H)}\).

If \(H_X\) is complete, every vertex of \(X\) is simplicial
in \(H_X\). Otherwise, by the induction hypothesis, \(H_X\)
has two nonadjacent simplicial vertices. Since \(S\) is a
clique, at least one of them lies in \(X\). In either case,
choose a simplicial vertex \(u_X\in X\) of \(H_X\).
As \(\N_H(u_X)=\N_{H_X}(u_X)\), the vertex \(u_X\) is also
simplicial in \(H\). Thus \(u_A\) and \(u_B\) are two
simplicial vertices of \(H\) with \(u_Au_B\notin E(H)\).
\end{proof}

\begin{claim}\label{clm-4.5}
There exists an ordering \(\pi=(x,y,v_3,\ldots,v_n)\in\ord_{xy}\)
such that \(G[A_i]\) is complete and \(\card{A_i}\ge2\) for
every \(3\le i\le n\).
\end{claim}

\begin{proof}[Proof of Claim~\ref{clm-4.5}]
Let \(G_n=G\). For \(i=n,n-1,\ldots,3\), suppose that \(G_i\)
is a biconnected chordal graph of order \(i\) containing \(xy\).
If \(G_i\) is complete, choose any vertex
\(v_i\in V(G_i)\sm\set{x,y}\). Otherwise, by
Claim~\ref{clm-4.4}, \(G_i\) has two nonadjacent simplicial
vertices. Since \(xy\in E(G_i)\), at least one of them lies
outside \(\set{x,y}\). Choose such a vertex as \(v_i\).
In either case, \(v_i\) is simplicial in \(G_i\).

Let \(G_{i-1}=G_i-v_i\). Since \(G_i\) is biconnected and
chordal, \(G_{i-1}\) is connected and chordal. Suppose that
\(i\ge4\) and let \(u\in V(G_{i-1})\). By the biconnectivity
of \(G_i\), any two distinct vertices of \(G_{i-1}-u\) are
joined by a path in \(G_i-u\). If this path contains \(v_i\),
let \(a\) and \(b\) be its predecessor and successor,
respectively. Since \(G_i[\N_{G_i}(v_i)]\) is complete, we
have \(ab\in E(G_i)\). Replacing the subpath \(av_ib\) by
\(ab\) yields a path in \(G_{i-1}-u\). Thus
\(G_{i-1}-u\) is connected for every \(u\in V(G_{i-1})\).
As \(\card{V(G_{i-1})}=i-1\ge3\), the graph \(G_{i-1}\)
is biconnected.

Continuing in this way, we obtain \(V(G_2)=\set{x,y}\).
Let \(v_1=x\), \(v_2=y\) and \(\pi=(v_1,\ldots,v_n)\).
For every \(3\le i\le n\), we have
\(G_i=G[\set{v_1,\ldots,v_i}]\), and hence
\(A_i=\N(v_i)\cap\set{v_1,\ldots,v_{i-1}} =\N_{G_i}(v_i)\).
Since \(v_i\) is simplicial in \(G_i\), the graph \(G[A_i]\)
is complete. Moreover, a vertex of degree one in \(G_i\)
would make its neighbor a cut vertex, contrary to the
biconnectivity of \(G_i\). Therefore,
\(\card{A_i}=\dt_{G_i}(v_i)\ge\delta(G_i)\ge2\).
In particular, \(\pi\in\ord_{xy}\).
\end{proof}

Fix an ordering \(\pi\) as in Claim~\ref{clm-4.5} and let
\(V_i=\set{v_1,\ldots,v_i}\) for \(2\le i\le n\).
Initially, mark \(x\) and leave \(y\) unmarked. At step
\(i\ge3\), mark all previously unmarked vertices of \(A_i\)
and leave \(v_i\) unmarked. Let \(M_i\) be the set of marked
vertices after step \(i\). Since marks are permanent,
\(M_2=\set x\) and \(M_i=M_{i-1}\cup A_i\) for \(3\le i\le n\).

\begin{claim}\label{clm-4.6}
Immediately before step \(i\), the set \(A_i\) contains at least
one marked vertex and at most one unmarked vertex.
\end{claim}

\begin{proof}[Proof of Claim~\ref{clm-4.6}]
We first show by induction that the unmarked vertices in
\(V_i\) form an independent set. For \(i=2\), only \(y\) is
unmarked. Suppose that the unmarked vertices in \(V_{i-1}\)
form an independent set. At step \(i\), we mark all the earlier
neighbors of \(v_i\). Thus none of the vertices that remain
unmarked in \(V_{i-1}\) is adjacent to \(v_i\). Together with
\(v_i\), they form an independent set in \(V_i\).

By Claim~\ref{clm-4.5}, \(A_i\) is a clique of size at least
two. Before step \(i\), at most one of its vertices is unmarked.
Hence
\[
   \card{A_i\cap M_{i-1}}
   =\card{A_i}-\card{A_i\sm M_{i-1}}\ge2-1=1.
\]
This proves the claim.
\end{proof}

By Claim~\ref{clm-4.6}, we may choose a parent
\(p_i\in A_i\cap M_{i-1}\) for each \(3\le i\le n\).
If step \(i\) marks a new vertex, denote it by \(q_i\).
We use \(q_i\) as an alternative parent of \(v_i\) when
adjusting the degrees in reverse order.

\begin{claim}\label{clm-4.7}
For every \(2\le i\le n\), there exists a spanning tree \(T_i\)
of \(G\) compatible with \(\pi\) such that \(v_jp_j\in E(T_i)\)
for every \(3\le j\le i\) and
\(\dt_{T_i}(v)\equiv1\pmod2\)
for every $v\in V(G)\sm M_i$.
\end{claim}

\begin{proof}[Proof of Claim~\ref{clm-4.7}]
We proceed by descending induction on \(i\). Let \(T_n\) be
the spanning tree of \(G\) with
\(E(T_n)=\set{xy}\cup\set{v_jp_j:3\le j\le n}\).
Since \(p_j\in A_j\) for every \(3\le j\le n\), the tree
\(T_n\) is compatible with \(\pi\). Moreover,
\(p_j\in M_{j-1}\subseteq M_n\), so no vertex of
\(V(G)\sm M_n\) has a child in \(T_n\). Hence
\(\dt_{T_n}(v)=1\) for every \(v\in V(G)\sm M_n\).

Suppose that \(T_i\) satisfies the claim for some \(3\le i\le n\).
Every vertex outside \(M_i\) has odd degree in \(T_i\).
By Claim~\ref{clm-4.6}, either \(M_i=M_{i-1}\) or
\(M_i=M_{i-1}\cup\set{q_i}\). In the latter case, it remains
to ensure that \(q_i\) also has odd degree.

\begin{case}\label{case-4.5}
Step \(i\) marked no new vertex or marked a vertex \(q_i\)
of odd degree in \(T_i\).

In either case, \(\dt_{T_i}(v)\equiv1\pmod2\) for every
\(v\in V(G)\sm M_{i-1}\). Thus we may take \(T_{i-1}=T_i\).
\end{case}

\begin{case}\label{case-4.6}
Step \(i\) marked \(q_i\) and \(\dt_{T_i}(q_i)\) is even.

By the induction hypothesis, \(p_iv_i\in E(T_i)\).
Since \(T_i\) is compatible with \(\pi\), the subgraph
\(T_i[V_{i-1}]\) is a tree containing \(xy\). Let \(R_i\)
and \(S_i\) be the components of \(T_i-\set{p_iv_i}\)
containing \(xy\) and \(v_i\), respectively. Then
\(\set{p_i,q_i}\subseteq A_i\subseteq V_{i-1} \subseteq V(R_i)\).
Since \(q_iv_i\in E(G)\) and \(v_i\in V(S_i)\), the edge
\(q_iv_i\) joins \(R_i\) and \(S_i\). Thus the spanning
subgraph \(T_{i-1}\) defined by
\[
   E(T_{i-1})=
   \bigl(E(T_i)\sm\set{p_iv_i}\bigr)\cup\set{q_iv_i}
\]
is a spanning tree of \(G\) containing \(xy\)
(see Figure~\ref{fig-4.1}). As \(q_i\in A_i\), the tree
\(T_{i-1}\) remains compatible with \(\pi\). Moreover,
\(v_jp_j\in E(T_{i-1})\) for every \(3\le j\le i-1\).

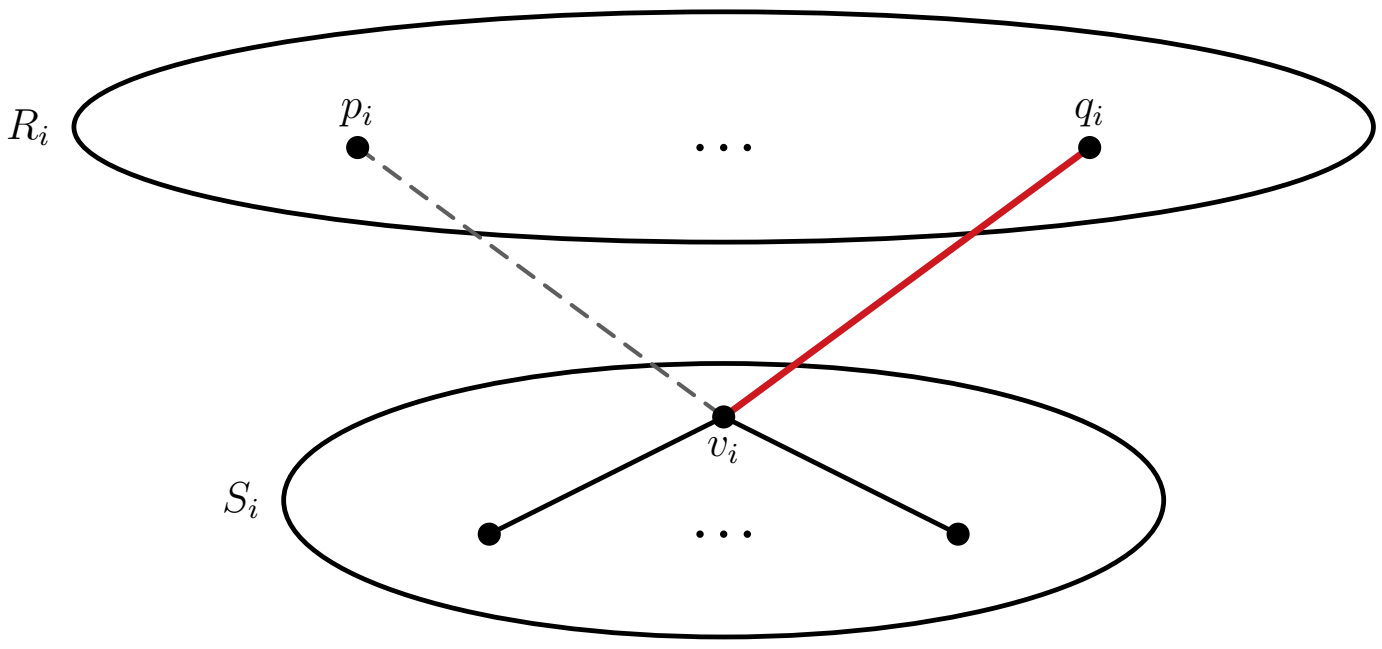
\begin{figure}[!htbp]
\centering
\begin{tikzpicture}[illustration]
  \coordinate (p) at (-3.56,1.35);
  \coordinate (q) at ( 3.56,1.35);
  \coordinate (v) at ( 0,-1.27);
  \coordinate (a) at (-2.28,-2.41);
  \coordinate (b) at ( 2.28,-2.41);
  \draw[region] (0,1.55) ellipse [x radius=6.32,y radius=1.12];
  \draw[region] (0,-2.08) ellipse [x radius=4.28,y radius=1.33];
  \node[left=5pt] at (-6.32,1.55) {\(R_i\)};
  \node[left=5pt] at (-4.28,-2.08) {\(S_i\)};
  \hcontinuation{0}{1.35}
  \draw[treeedge] (a)--(v)--(b);
  \draw[formeredge] (p)--(v);
  \draw[fresh] (q)--(v);
  \namedpoint{p}{above}{p_i}
  \namedpoint{q}{above}{q_i}
  \namedpoint{v}{below}{v_i}
  \pointat{a} \pointat{b}
  \hcontinuation{0}{-2.41}
\end{tikzpicture}
\caption{Reattaching the branch rooted at \(v_i\).}
\label{fig-4.1}
\end{figure}

For every \(v\in V(G)\), we have
\[
   \dt_{T_{i-1}}(v)-\dt_{T_i}(v)=
   \begin{cases}
      -1, & v=p_i,\\[3pt]
       1, & v=q_i,\\[3pt]
       0, & v\in V(G)\sm\set{p_i,q_i}.
   \end{cases}
\]
In particular,
\(\dt_{T_{i-1}}(q_i)=\dt_{T_i}(q_i)+1\equiv1\pmod2\).
Both \(p_i\) and \(q_i\) belong to \(M_i\), so the degrees
of all vertices outside \(M_i\) remain odd. Since
\(M_i\sm M_{i-1}=\set{q_i}\), every vertex outside
\(M_{i-1}\) now has odd degree in \(T_{i-1}\).
\end{case}

In both cases, \(T_{i-1}\) satisfies the required conditions.
This completes the induction.
\end{proof}

By Claim~\ref{clm-4.7} with \(i=2\), there exists a spanning
tree \(T=T_2\) compatible with \(\pi\) such that
\(\dt_T(v)\equiv1\pmod2\) for every \(v\in V(G)\sm\set x\),
since \(M_2=\set x\). As \(n\) is even, we have
\[
   \dt_T(x)=2(n-1)-\sum_{v\in V(G)\sm\set x}\dt_T(v)
   \equiv-(n-1)\equiv1\pmod2.
\]
Thus \(T\) is an OST of \(G\) containing \(xy\).

\Needspace{8\baselineskip}
For each \(v\in V(G)\), we have
\(c_T(v)=\dt_T(v)-1\equiv0\pmod2\). Pair the children of
each vertex \(v\). For every such pair \(v_i,v_j\), we have
\(v\in A_i\cap A_j\), and hence \(v_iv_j\in E(\HH)\).
Since each child has exactly one parent, these pairs form
a matching \(M\) in \(\HH\) with
\[
   \card M=\frac{1}{2}\sum_{v\in V(G)}c_T(v)
   =\frac{2(n-1)-n}{2}
   =\frac{n-2}{2}
   =\frac{\card{V(\HH)}}{2}.
\]
Hence \(M\) is a perfect matching in \(\HH\), as required
by Corollary~\ref{cor-2.7}. Since \(xy\) was arbitrary,
the proof is complete.
\end{proof}

\subsection{Subcubic graphs}\label{subsec-4.4}

\begin{proof}[Proof of Theorem~\ref{thm-2.12}]
Let \(D\) be a connected dominating set of \(G\) with
\(\card D=s\). Since \(\dt_D(v)\ge1\) for every
\(v\in V(G)\sm D\) and \(\card{E(G[D])}\ge s-1\), we have
\[
   n-s\le\ed(D,V(G)\sm D)
   =\sum_{v\in D}\dt_G(v)-2\card{E(G[D])}
   \le3s-2(s-1)=s+2.
\]
Thus \(2s\ge n-2\), and hence
\(\gamma_c(G)\ge\frac{n}{2}-1\).
Moreover, \(s=\frac{n}{2}-1\) if and only if equality holds
throughout, that is, \(G[D]\) is a tree, \(\dt_G(v)=3\)
for every \(v\in D\) and \(\dt_D(v)=1\) for every
\(v\in V(G)\sm D\).

Suppose that \(\card D=\frac{n}{2}-1\). Let \(T_D\) be the
spanning subgraph of \(G\) with
\[
   E(T_D)=\set{uv\in E(G):\set{u,v}\cap D\ne\varnothing}
   =E(G)\sm E(G-D).
\]
Since \(G[D]\) is a tree and \(\dt_D(v)=1\) for every
\(v\in V(G)\sm D\), the graph \(T_D\) is connected and
\(\card{E(T_D)}=(s-1)+(n-s)=n-1\). Thus \(T_D\) is a
spanning tree of \(G\). Moreover,
\[
   \dt_{T_D}(v)=
   \begin{cases}
      \dt_G(v)=3, & v\in D,\\[3pt]
      \dt_D(v)=1, & v\in V(G)\sm D.
   \end{cases}
\]
Hence \(T_D\) is an OST of \(G\) with internal vertex set \(D\).

Conversely, let \(T\) be an OST of \(G\). Since
\(\Delta(G)\le3\), we have \(\dt_T(v)\in\set{1,3}\) for every
\(v\in V(G)\). Let \(D=\set{v\in V(G):\dt_T(v)=3}\).
As \(n\ge4\), no two leaves of \(T\) are adjacent, and the
unique path in \(T\) between any two vertices of \(D\) lies
entirely in \(D\). Thus \(T[D]\) is connected and
\(\dt_D(v)\ge1\) for every \(v\in V(G)\sm D\).
Hence \(D\) is a connected dominating set of \(G\). By the
degree sum formula,
\[
   2(n-1)=\sum_{v\in V(G)}\dt_T(v)
   =3\card D+(n-\card D)=n+2\card D.
\]
Consequently, \(\card D=\frac{n}{2}-1=\gamma_c(G)\).
Since \(\dt_T(v)=\dt_G(v)=3\) for every \(v\in D\) and
\(T\) contains no edge joining two leaves, we have
\(E(T)=E(G)\sm E(G-D)=E(T_D)\).

Therefore, if \(\gamma_c(G)>\frac{n}{2}-1\), then \(G\)
has no OST. If \(\gamma_c(G)=\frac{n}{2}-1\), the map
\(D\mapsto T_D\) is a bijection between the minimum connected
dominating sets of \(G\) and the OSTs of \(G\).
In this equality case, \(F\subseteq E(T_D)\) if and only if
\(D\cap\set{u,v}\ne\varnothing\) for every \(uv\in F\). 
Thus \(D\mapsto T_D\) maps \(\mathcal D_F\) bijectively onto
the set of OSTs of \(G\) containing \(F\).
\end{proof}

\begin{proof}[Proof of Corollary~\ref{cor-2.13}]
Let \(U=\bigcup_{D\in\mathcal D_{\varnothing}}D\) be the union
of all minimum connected dominating sets of \(G\).
For every \(xy\in E(G)\), we have
\[
   \mathcal D_{\set{xy}}
   =\set{D\in\mathcal D_{\varnothing}:
   D\cap\set{x,y}\ne\varnothing}.
\]
Thus \(\mathcal D_{\set{xy}}\ne\varnothing\) if and only if
\(U\cap\set{x,y}\ne\varnothing\). By Theorem~\ref{thm-2.12}
with \(F=\set{xy}\), the edge \(xy\) belongs to an OST if
and only if \(\gamma_c(G)=\frac{n}{2}-1\) and
\(U\cap\set{x,y}\ne\varnothing\).

Consequently, every edge of \(G\) belongs to an OST if and
only if \(\gamma_c(G)=\frac{n}{2}-1\) and \(U\) is a vertex
cover of \(G\).
\end{proof}

\section{Proofs for graphs with a dominating clique}\label{sec-5}

\subsection{Attachments to a dominating clique}\label{subsec-5.1}

Let \(G\) be a graph of even order with a dominating clique
\(D\) of size \(k\ge2\). As in Section~\ref{subsec-2.4}, write
\(X=V(G)\sm D\) and \(H=G-D\).

\begin{proof}[Proof of Theorem~\ref{thm-2.16}]
We first show how to extend a spanning forest by adding edges
within \(D\).

\begin{claim}\label{clm-5.1}
Let \(F\) be a spanning forest of \(G\) such that every
component of \(F\) contains exactly one vertex of \(D\) and
\(\dt_F(u)\equiv1\pmod2\) for every \(u\in X\).
If some vertex of \(D\) has even degree in \(F\), then \(F\)
can be extended to an OST of \(G\).
\end{claim}

\begin{proof}[Proof of Claim~\ref{clm-5.1}]
Let \(P\) be the set of vertices of \(D\) with even degree
in \(F\). Since \(G\) has even order and every vertex of
\(X\) has odd degree in \(F\), we have
\[
   0\equiv2\card{E(F)}
   =\sum_{v\in V(G)}\dt_F(v)
   \equiv\card X+k-\card P
   \equiv-\card P\pmod2.
\]
Thus \(\card P\) is even. As \(P\ne\varnothing\), we have
\(\card P\ge2\).

Choose two distinct vertices \(a,b\in P\). Since \(G[D]\)
is complete, there exists a path from \(a\) to \(b\) whose
set of internal vertices is \(D\sm P\). If \(D=P\), take
the edge \(ab\). Joining each vertex of \(P\sm\set{a,b}\)
to \(a\), we obtain a tree \(R\) on \(D\) such that
\[
   \dt_R(v)=
   \begin{cases}
      1+(\card P-2)=\card P-1, & v=a,\\[3pt]
      1, & v\in P\sm\set a,\\[3pt]
      2, & v\in D\sm P.
   \end{cases}
\]
Since \(\card P\) is even, \(\dt_R(v)\) is odd for every
\(v\in P\) and even for every \(v\in D\sm P\).

Let \(T=F\cup R\). Since every component of \(F\) contains
exactly one vertex of \(D\), we have \(c(F)=k\) and
\(E(F)\cap E(R)=\varnothing\). Thus \(T\) is connected and
\(\card{E(T)}=\card{E(F)}+\card{E(R)} =(n-k)+(k-1)=n-1\).
Hence \(T\) is a spanning tree of \(G\). For every \(v\in D\),
we have
\[
   \dt_T(v)=\dt_F(v)+\dt_R(v)\equiv
   \begin{cases}
      0+1=1, & v\in P,\\[3pt]
      1+0=1, & v\in D\sm P
   \end{cases}
   \pmod2.
\]
Moreover, \(\dt_T(u)=\dt_F(u)\equiv1\pmod2\) for every
\(u\in X\). Thus \(T\) is an OST of \(G\).
\end{proof}

\ssec{Necessity}
Suppose that \(G\) has no OST. Since \(D\)
dominates \(X\), we may choose an arbitrary
\(f(u)\in\N_D(u)\) for each \(u\in X\). Let \(F\) be the
spanning forest of \(G\) with
\(E(F)=\set{uf(u):u\in X}\).
Every component of \(F\) contains exactly one vertex of \(D\),
and \(\dt_F(u)=1\) for every \(u\in X\).
By Claim~\ref{clm-5.1}, every vertex of \(D\) must have
odd degree in \(F\).

Suppose that \(\dt_D(u)\ge2\) for some \(u\in X\). Let
\(a=f(u)\) and choose \(b\in\N_D(u)\sm\set a\).
Consider the spanning forest \(F'\) with
\(E(F')=\bigl(E(F)\sm\set{ua}\bigr)\cup\set{ub}\).
Every component of \(F'\) still contains exactly one vertex
of \(D\), and \(\dt_{F'}(v)=1\) for every \(v\in X\).
Since \(\dt_{F'}(a)=\dt_F(a)-1\) and
\(\dt_{F'}(b)=\dt_F(b)+1\), both \(a\) and \(b\) have even
degree in \(F'\). By Claim~\ref{clm-5.1}, \(F'\) extends to
an OST of \(G\), a contradiction.
Hence \(\dt_D(u)=1\) for every \(u\in X\), proving (i).

By (i), \(f(u)\) is uniquely determined for every \(u\in X\).
For every \(a\in D\), its neighbors in \(F\) are precisely
the vertices of \(X_a\). Hence
\(\card{X_a}=\dt_F(a)\equiv1\pmod2\), proving (ii).

Suppose that (iii) fails. Then there exists a path \(uvw\)
of length two in \(H\) such that \(f(u)\ne f(w)\).
Let \(a=f(u)\) and \(b=f(w)\), and let \(F'\) be the
spanning subgraph of \(G\) with
\[
   E(F')=\bigl(E(F)\sm\set{ua,wb}\bigr)
   \cup\set{uv,wv}.
\]
Deleting \(ua\) and \(wb\) isolates \(u\) and \(w\),
respectively. Attaching both vertices to \(v\) as leaves
yields a spanning forest in which every component contains
exactly one vertex of \(D\). Moreover,
\[
   \dt_{F'}(z)=
   \begin{cases}
      3, & z=v,\\[3pt]
      1, & z\in X\sm\set v.
   \end{cases}
\]
Since \(\dt_{F'}(a)=\dt_F(a)-1\) and
\(\dt_{F'}(b)=\dt_F(b)-1\), both \(a\) and \(b\) have even
degree in \(F'\). Claim~\ref{clm-5.1} again yields an OST of
\(G\), a contradiction. This proves (iii).

\ssec{Sufficiency}
Assume that (i), (ii) and (iii) hold. Regard \(f(u)\) as the
color of \(u\) for every \(u\in X\).

\begin{claim}\label{clm-5.2}
At most two colors occur in any connected subgraph \(C\) of
\(H\). If two colors occur, their color classes form a
bipartition of \(C\).
\end{claim}

\begin{proof}[Proof of Claim~\ref{clm-5.2}]
The assertion is immediate if \(C\) has only one vertex.
Suppose that \(\card{V(C)}\ge2\) and fix an edge
\(u_0u_1\in E(C)\). For any walk \(u_0u_1\cdots u_\ell\)
in \(C\), condition~(iii) implies that
\(f(u_{i+2})=f(u_i)\) whenever \(u_i\ne u_{i+2}\).
The equality also holds when \(u_i=u_{i+2}\). Hence
\[
   f(u_i)=
   \begin{cases}
      f(u_0), & i\equiv0\pmod2,\\[3pt]
      f(u_1), & i\equiv1\pmod2
   \end{cases}
   \qquad (0\le i\le\ell).
\]
Since \(C\) is connected, every vertex of \(C\) is the last
vertex of some walk starting with \(u_0u_1\). Thus the only
possible colors in \(C\) are \(f(u_0)\) and \(f(u_1)\).

Suppose that \(f(u_0)=a\ne b=f(u_1)\). Every edge of \(C\)
is the last edge of some walk starting with \(u_0u_1\).
By the preceding equality, its endpoints have distinct
colors. Therefore, both \(V(C)\cap X_a\) and \(V(C)\cap X_b\)
are independent in \(C\), proving the claim.
\end{proof}

Suppose, to the contrary, that \(G\) contains an OST \(T\). For a
component \(C\) of \(T-D\), let \(t\) be
the number of edges of \(T\) joining \(C\) to \(D\). For
each \(a\in D\), let \(t_a\) count those ending at \(a\).

If \(t_a\ge2\), two neighbors of \(a\) in \(C\) and the path
between them in \(C\) would form a cycle with \(a\) in \(T\).
Thus \(t_a\le1\) for each \(a\in D\). By (i), \(t_a=0\)
unless the color \(a\) occurs in \(C\). Since \(T\) is
connected and at most two colors occur in \(C\) by
Claim~\ref{clm-5.2}, we have \(1\le t=\sum_{a\in D}t_a\le2\).

\begin{claim}\label{clm-5.3}
For each \(a\in D\), the color \(a\) occurs an odd number
of times in \(C\) if and only if exactly one edge of \(T\)
joins \(C\) to \(D\) and this edge ends at \(a\).
\end{claim}

\begin{proof}[Proof of Claim~\ref{clm-5.3}]
Let \(s=\card{V(C)}\). Since \(C\) is a component of \(T-D\),
all edges of \(T\) leaving \(C\) end in \(D\). Hence
\(\ed_T(V(C),V(G)\sm V(C))=t\). By~\eqref{e-1} and
\(\card{E(C)}=s-1\), we obtain
\begin{equation}\label{e-6}
   s\equiv\sum_{u\in V(C)}\dt_T(u)
   =2\card{E(C)}+t=2(s-1)+t\equiv t\pmod2.
\end{equation}

If the color \(a\) does not occur in \(C\), then
\(\card{V(C)\cap X_a}=t_a=0\). We need only consider
the colors that occur in \(C\).

\begin{case}\label{case-5.1}
Only one color \(a\) occurs in \(C\).

All edges of \(T\) from \(C\) to \(D\) end at \(a\), so
\(1\le t=t_a\le1\). By~\eqref{e-6},
\(\card{V(C)\cap X_a}=s\equiv t=1\pmod2\).
Thus the claim holds.
\end{case}

\begin{case}\label{case-5.2}
Two distinct colors \(a\) and \(b\) occur in \(C\).

By Claim~\ref{clm-5.2}, \(V(C)\cap X_a\) and
\(V(C)\cap X_b\) form a bipartition
of \(C\). Thus every edge of \(C\) has exactly one endpoint
in each of these two sets. For every \(c\in\set{a,b}\),
we have
\[
   \card{V(C)\cap X_c}
   \equiv\sum_{u\in V(C)\cap X_c}\dt_T(u)
   =\card{E(C)}+t_c=s-1+t_c\pmod2.
\]

\begin{subcase}\label{subcase-5.2.1}
\(t=1\).

By~\eqref{e-6}, \(s\equiv1\pmod2\). Since
\(t_a+t_b=1\), we have
\(\card{V(C)\cap X_c}\equiv s-1+t_c \equiv t_c\pmod2\)
for every $c\in\set{a,b}$.
Hence \(\card{V(C)\cap X_c}\) is odd if and only if
\(t_c=1\).
\end{subcase}

\begin{subcase}\label{subcase-5.2.2}
\(t=2\).

Since \(t_a+t_b=2\) and \(\max\set{t_a,t_b}\le1\),
we have \(t_a=t_b=1\). By~\eqref{e-6}, \(s\equiv0\pmod2\).
Thus
\(\card{V(C)\cap X_c}\equiv s-1+t_c =s\equiv0\pmod2\)
for every $c\in\set{a,b}$.
In particular, both color classes have even cardinality.
\end{subcase}
\end{case}

This completes the proof of the claim.
\end{proof}

For each \(a\in D\), let \(r_a\) count the components of
\(T-D\) joined to \(D\) by a single edge of \(T\) ending at
\(a\). Summing over all components \(C\) of \(T-D\) and
using Claim~\ref{clm-5.3} and condition~(ii), we obtain
\[
   r_a\equiv\sum_C\card{V(C)\cap X_a}
   =\card{X_a}\equiv1\pmod2.
\]

Contract each component \(C\) of \(T-D\) to a vertex \(z_C\)
and denote the resulting tree by \(T'\). Each \(z_C\) has
degree one or two in \(T'\).
Delete all vertices \(z_C\) of degree one. For each remaining
vertex \(z_C\) with \(\N_{T'}(z_C)=\set{a,b}\), replace the
path \(az_Cb\) by the edge \(ab\). Since \(G[D]\) is complete,
\(ab\in E(G)\). Each operation preserves connectivity and
acyclicity. In particular, a repeated edge would correspond
to a cycle in \(T'\). Thus the resulting graph \(R\) is a
tree on \(D\).

For every \(a\in D\), deleting the vertices \(z_C\) of degree
one decreases the degree of \(a\) by exactly \(r_a\), whereas
replacing the paths of length two preserves its degree.
Consequently,
\[
   \dt_R(a)=\dt_{T'}(a)-r_a
   =\dt_T(a)-r_a\equiv1-1\equiv0\pmod2.
\]
However, \(\card{V(R)}=k\ge2\), so \(R\) has at least two
vertices of degree one, a contradiction. Hence \(G\) has no
OST. This completes the proof.
\end{proof}

\begin{proof}[Proof of Corollary~\ref{cor-2.18}]
Let \(A\) be the vertex set of a component of \(\overline G\)
and let \(B=V(G)\sm A\). Since \(\overline G\) is disconnected,
both \(A\) and \(B\) are nonempty and
\(\ed(A,B)=\card A\card B\). We distinguish two cases.

\begin{case}\label{case-5.3}
\(E(G[A])\cup E(G[B])\ne\varnothing\).

By symmetry, we may assume that \(aa'\in E(G[A])\).
Choose any \(b\in B\). Since every vertex of \(A\) is adjacent
to every vertex of \(B\), the set \(\set{a,b}\) is a dominating
clique. The vertex \(a'\) is adjacent to both \(a\) and \(b\),
so condition~(i) of Theorem~\ref{thm-2.16} fails.
Hence \(G\) contains an OST. Since \(aa'ba\)
is a triangle in \(G\), the graph \(G\) is not bipartite.
\end{case}

\begin{case}\label{case-5.4}
\(E(G[A])=E(G[B])=\varnothing\).

Since \(\ed(A,B)=\card A\card B\), we have
\(G\cong K_{\card A,\card B}\). Moreover,
\(\card A\equiv\card B\pmod2\), as \(n=\card A+\card B\)
is even.

\begin{subcase}\label{subcase-5.4.1}
\(\card A\equiv\card B\equiv0\pmod2\).

Suppose that \(G\) contains an OST \(T\).
Since every edge of \(T\) has exactly one endpoint in \(A\),
we have
\[
   0\equiv\card A
   \equiv\sum_{u\in A}\dt_T(u)
   =\card{E(T)}=n-1\equiv1\pmod2,
\]
a contradiction.
\end{subcase}

\begin{subcase}\label{subcase-5.4.2}
\(\card A\equiv\card B\equiv1\pmod2\).

Choose \(a\in A\) and \(b\in B\). Let \(T\) be the spanning
subgraph of \(G\) with
\[
   E(T)=\set{ab}\cup\set{ub:u\in A\sm\set a}
   \cup\set{av:v\in B\sm\set b}.
\]
Clearly, \(T\) is connected and
\(\card{E(T)}=1+(\card A-1)+(\card B-1)=n-1\).
Thus \(T\) is a spanning tree of \(G\). For every
\(v\in V(G)\), we have
\[
   \dt_T(v)=
   \begin{cases}
      \card B, & v=a,\\[3pt]
      \card A, & v=b,\\[3pt]
      1, & v\in V(G)\sm\set{a,b}.
   \end{cases}
\]
Hence \(\dt_T(v)\equiv1\pmod2\) for every \(v\in V(G)\),
so \(T\) is an OST of \(G\).
\end{subcase}
\end{case}

Combining the two cases completes the proof.
\end{proof}

\subsection{The component bound and its sharpness}\label{subsec-5.2}

Let \(k\) and \(H\) be as in Theorem~\ref{thm-2.19}. For each
\(G\in\mathcal G(k,H)\), let \(D\) denote the vertex set of
the copy of \(K_k\) used in its construction. Recall that
\(b(H)\) counts the bipartite components of \(H\) whose two
parts both have odd cardinality.

\begin{proof}[Proof of Theorem~\ref{thm-2.19}]
\ssec{Sufficiency}
Suppose that \(o(H)+2b(H)<k\). Assume, to the contrary, that
some \(G\in\mathcal G(k,H)\) has no OST.
By Theorem~\ref{thm-2.16}(i), every \(u\in V(H)\) has a unique
neighbor \(f(u)\) in \(D\). As in the proof of
Theorem~\ref{thm-2.16}, regard \(f(u)\) as the color of \(u\)
and let \(X_a=\set{u\in V(H):f(u)=a}\) for each \(a\in D\).

For each component \(C\) of \(H\), let \(p(C)\) be the number
of colors that occur an odd number of times in \(C\).
By Theorem~\ref{thm-2.16}(ii), for every \(a\in D\),
\[
   \sum_C\card{V(C)\cap X_a}=\card{X_a}\equiv1\pmod2,
\]
where the sum is over all components of \(H\). Thus each of
the \(k\) colors occurs an odd number of times in at least
one component, so \(k\le\sum_C p(C)\).

\begin{claim}\label{clm-5.4}
We have \(\sum_C p(C)\le o(H)+2b(H)\).
\end{claim}

\begin{proof}[Proof of Claim~\ref{clm-5.4}]
Fix a component \(C\) of \(H\).
By Claim~\ref{clm-5.2} in the proof of Theorem~\ref{thm-2.16},
at most two colors occur in \(C\).
Thus \(0\le p(C)\le2\). Counting the vertices of \(C\) by color,
we obtain
\[
   \card{V(C)}=\sum_{a\in D}\card{V(C)\cap X_a}
   \equiv p(C)\pmod2.
\]
We distinguish two cases according to the parity of
\(\card{V(C)}\).

\begin{case}\label{case-5.5}
\(\card{V(C)}\equiv1\pmod2\).

Since \(0\le p(C)\le2\) and \(p(C)\equiv1\pmod2\), we have
\(p(C)=1\).
\end{case}

\begin{case}\label{case-5.6}
\(\card{V(C)}\equiv0\pmod2\).

In this case, \(p(C)\in\set{0,2}\). Suppose that \(p(C)=2\).
Then exactly two colors, say \(a\) and \(b\), occur in \(C\),
each an odd number of times.
By Claim~\ref{clm-5.2} in the proof of Theorem~\ref{thm-2.16},
\(V(C)\cap X_a\) and \(V(C)\cap X_b\) form a bipartition of \(C\).
Moreover,
\(\card{V(C)\cap X_a}\equiv \card{V(C)\cap X_b}\equiv1\pmod2\).
Thus \(C\) is one of the components counted by \(b(H)\).
In particular, \(p(C)=0\) for every component of even order
that \(b(H)\) does not count.
\end{case}

Each component of odd order contributes one to the sum, and
at most \(b(H)\) components of even order contribute two each.
Hence \(\sum_C p(C)\le o(H)+2b(H)\), as claimed.
\end{proof}

By Claim~\ref{clm-5.4}, we have
\[
   k\le\sum_C p(C)
   \le o(H)+2b(H)<k,
\]
a contradiction. Hence every member of \(\mathcal G(k,H)\)
contains an OST.

\ssec{Necessity}
Suppose that \(w=o(H)+2b(H)\ge k\). We construct a graph
\(G\in\mathcal G(k,H)\) with no OST.

Partition \(V(H)\) by taking the two parts of each component
counted by \(b(H)\) as separate sets and keeping the vertex
set of every other component intact. Each component of odd
order contributes one set of odd cardinality, and each
component counted by \(b(H)\) contributes two. The remaining
sets all have even cardinality.

Thus exactly \(o(H)+2b(H)=w\) sets have odd cardinality.
List the sets as \(S_1,\ldots,S_r\), with the \(w\) sets
of odd cardinality first. Since \(k+\card{V(H)}\) is even,
we have
\[
   w-k=o(H)+2b(H)-k
   \equiv\card{V(H)}-k
   \equiv\card{V(H)}+k\equiv0\pmod2.
\]

Let \(D=\set{a_1,\ldots,a_k}\) be the vertex set of a copy
of \(K_k\) disjoint from \(H\). Since \(w\ge k\), for each
\(u\in S_i\), define
\[
   f(u)=
   \begin{cases}
      a_i, & 1\le i\le k,\\[3pt]
      a_1, & k+1\le i\le r.
   \end{cases}
\]
Let \(G\) be the graph obtained from the disjoint union of
\(K_k\) and \(H\) by adding the edges \(uf(u)\) for all
\(u\in V(H)\). Clearly, \(G\in\mathcal G(k,H)\).

\begin{claim}\label{clm-5.5}
The graph \(G\) satisfies conditions~(i), (ii) and (iii)
of Theorem~\ref{thm-2.16}.
\end{claim}

\begin{proof}[Proof of Claim~\ref{clm-5.5}]
By construction, \(\N_D(u)=\set{f(u)}\) for every
\(u\in V(H)\), proving (i).

For each \(2\le i\le k\), we have \(X_{a_i}=S_i\), and
hence \(\card{X_{a_i}}=\card{S_i}\equiv1\pmod2\).
Furthermore, \(X_{a_1}=S_1\cup\bigcup_{i=k+1}^{r}S_i\).
Since \(w-k\equiv0\pmod2\), we obtain
\[
   \card{X_{a_1}}
   =\card{S_1}+\sum_{i=k+1}^{r}\card{S_i}
   \equiv1+(w-k)\equiv1\pmod2.
\]
Thus (ii) holds.

Consider a path \(uvz\) of length two in \(H\). If its
component forms a single set in the partition, then
\(f(u)=f(v)=f(z)\). Otherwise, the component is bipartite
and \(u,z\) lie in the same part. They therefore belong
to the same set of the partition, so \(f(u)=f(z)\).
This proves (iii).
\end{proof}

By Claim~\ref{clm-5.5} and Theorem~\ref{thm-2.16}, \(G\) has
no OST. Hence \(o(H)+2b(H)<k\) is necessary.
This completes the proof.
\end{proof}

\begin{proof}[Proof of Corollary~\ref{cor-2.20}]
Let \(H=G-D\). Since every component counted by \(b(H)\)
has even order, we have \(b(H)\le c(H)-o(H)\).
By hypothesis,
\[
   o(H)+2b(H)\le o(H)+2\bigl(c(H)-o(H)\bigr)
   =2c(H)-o(H)<k.
\]
As \(G\in\mathcal G(k,H)\), Theorem~\ref{thm-2.19} implies
that \(G\) contains an OST.

In particular, if \(H\) is connected and \(k\ge3\), then
\(2c(H)-o(H)=2-o(H)\le2<k\), and the conclusion follows.
\end{proof}

The bound in Corollary~\ref{cor-2.20} is best possible even
when the orders of all components of \(G-D\) are prescribed.
Fix any list of positive integers whose sum has the same
parity as \(k\). For each odd order on the list, take a path
of that order, allowing a single vertex. For each even order
\(s\), take the star \(K_{1,s-1}\). Let \(H\) be the disjoint
union of these graphs.

The two parts of each star have odd cardinalities \(1\) and
\(s-1\). Thus every component of even order contributes one
to \(b(H)\), so \(b(H)=c(H)-o(H)\) and
\[
   o(H)+2b(H)=o(H)+2\bigl(c(H)-o(H)\bigr)=2c(H)-o(H).
\]
Thus, whenever \(2c(H)-o(H)\ge k\), Theorem~\ref{thm-2.19}
ensures the existence of a graph \(G\in\mathcal G(k,H)\)
with no OST.

In particular, for every \(k\ge2\), Example~\ref{ex-2.21}
attains equality in \(2c(H)-o(H)=k\) with every component
of \(H\) of order at most two.

\Needspace{9\baselineskip}
\section{Concluding remarks and further problems}\label{sec-6}

For connected graphs of even order \(n\ge10\) with
\(\delta(G)\ge\frac{n}{2}-1\), Theorem~\ref{thm-2.2} shows that
the two necessary parity conditions following~\eqref{e-1} are
also sufficient. We ask whether the same conclusion holds under
a weaker condition on degree sums.

\begin{problem}\label{prob-6.1}
Let \(G\) be a connected graph of even order \(n\ge10\) such that
\[
   \dt_G(u)+\dt_G(v)\ge n-2
\]
for every pair of nonadjacent vertices \(u,v\). If \(G\) has no
OST, must \(G\) be bipartite with both parts of
even cardinality or have a bridge whose deletion leaves two
components of even order?
\end{problem}

The degree sum condition in Problem~\ref{prob-6.1} allows
the two cliques in the bridge example to have different orders.
Indeed, join \(K_s\) and \(K_{n-s}\) by a single edge, where
\(s\) is even and \(2\le s<\frac{n}{2}\). The minimum degree
is \(s-1<\frac{n}{2}-1\), but every nonadjacent pair has degree
sum at least \((s-1)+(n-s-1)=n-2\).

By Theorem~\ref{thm-2.4}, the sharp minimum degree bound for
prescribing one edge is \(\frac{n}{2}+1\) for every even
\(n\ge4\). Theorem~\ref{thm-2.12} treats a prescribed set of
edges in subcubic graphs. For general graphs, even the case of
a prescribed matching leads to the following question.

\begin{problem}\label{prob-6.2}
Let \(n\ge6\) be even and let \(2\le r\le\frac{n}{2}-1\).
Determine the least integer \(d\) such that, in every graph
\(G\) of order \(n\) with \(\delta(G)\ge d\), each matching of
size \(r\) extends to an OST of \(G\).
\end{problem}

The restriction \(r<\frac{n}{2}\) is necessary. If an OST \(T\)
contained a perfect matching \(M\), then \(T-M\) would be a forest
with \(n-1-\frac{n}{2}=\frac{n}{2}-1>0\) edges and
\(\dt_{T-M}(v)=\dt_T(v)-1\equiv0\pmod2\) for every \(v\in V(G)\).
This is impossible since every forest with an edge has a leaf.
In \(K_n\), every smaller matching
extends to one of size \(\frac{n}{2}-1\). Join the two unmatched
vertices by a path whose internal vertices consist of one endpoint
of each matching edge. Adding the matching edges to this path
produces a spanning tree in which every vertex has degree one
or three.

The bound in Theorem~\ref{thm-2.19} need not suffice for a
prescribed edge. Let \(k\ge4\) be even and let \(H=K_2\).
Since \(o(H)+2b(H)=2<k\), every graph \(G\in\mathcal G(k,H)\)
has an OST. If each vertex of \(H\) has just
one neighbor in the clique, then both vertices of \(H\) have
degree two in \(G\). They must therefore be leaves in any OST. As two
leaves of a tree of order greater than two
cannot be adjacent, no such tree contains the edge of \(H\).

\begin{problem}\label{prob-6.3}
Characterize the pairs \((k,H)\) with \(k\ge2\) and
\(k+\card{V(H)}\) even for which every edge of every graph
\(G\in\mathcal G(k,H)\) lies in an OST of \(G\).
\end{problem}

For Problem~\ref{prob-6.3}, it suffices to consider graphs in
which each vertex of \(H\) has exactly one neighbor in the
clique. Indeed, fix an edge \(e\) of \(G\). For each vertex of
\(H\), retain just one edge to the clique, choosing \(e\) if
it joins that vertex to the clique. The resulting spanning
subgraph still belongs to \(\mathcal G(k,H)\) and contains \(e\).
Any OST through \(e\) in this subgraph is also
an OST of \(G\).

\medskip
\noindent\textbf{Disclosure of AI use.}
Early in our study of minimum degree conditions for OSTs, we obtained the
following refinement with the help of
ChatGPT 6.2-Astra. Let \(G\) be a simple graph of even order
\(n\). If \(\delta(G)\ge\frac{n}{2}\), then \(G\) contains an
OST unless \(4\mid n\) and
\(G\cong K_{\frac{n}{2},\frac{n}{2}}\).
The simplicity and elegance of this result led us to ask how
far we could lower the minimum degree bound while still
characterizing all exceptional graphs. ChatGPT 6.2-Astra later
helped us complete the proof of Lemma~\ref{lem-3.3}. It also
suggested exploring the connection between OSTs
and matchings and outlined an approach to the proof of
Theorem~\ref{thm-2.6}. We used DeepSeek Harness to proofread the
English and review the logical structure of the arguments.
We independently verified the mathematical
claims and rewrote the material developed with AI assistance.
We take full responsibility for the content of this paper.

\medskip
\noindent\textbf{Data availability.} No datasets were generated or analysed in this study.

\smallskip
\noindent\textbf{Declaration of competing interest.} The authors declare that they have no known competing financial interests or personal relationships that could have
appeared to influence the work reported in this paper.

\Needspace{8\baselineskip}
\phantomsection
\end{document}